\documentclass[11pt]{article}
\usepackage[margin=2.5cm]{geometry}
\usepackage{amsmath}
\usepackage{amssymb}
\usepackage{amsthm}
\usepackage{mathtools}
\usepackage{booktabs}
\usepackage{enumitem}
\usepackage[numbers,sort&compress]{natbib}
\usepackage[hidelinks]{hyperref}
\hypersetup{
  pdftitle={Convergence of diffusion synthetic acceleration in several space dimensions},
  pdfauthor={M. Schlottbom}
}

\numberwithin{equation}{section}
\theoremstyle{plain}
\newtheorem{theorem}{Theorem}[section]
\newtheorem{lemma}[theorem]{Lemma}
\newtheorem{proposition}[theorem]{Proposition}
\newtheorem{corollary}[theorem]{Corollary}
\newtheorem{remark}[theorem]{Remark}

\newenvironment{keywords}{\par\medskip\noindent\textbf{Keywords.}~}{\par}
\newenvironment{MSCcodes}{\par\smallskip\noindent\textbf{MSC codes.}~}{\par}

\newcommand{\PP}{\mathcal{P}}
\newcommand{\Wp}{\mathbb{W}}
\newcommand{\Wo}{\mathbb{W}_0}
\newcommand{\ds}{\,\mathrm{d}s}
\newcommand{\Om}{\mathcal{R}}
\newcommand{\dOm}{\partial\mathcal{R}}
\newcommand{\Omext}{\mathcal{R}_{\mathrm{ext}}}
\newcommand{\rr}{\theta}
\newcommand{\sigt}{\sigma_t}
\newcommand{\sigs}{\sigma_s}
\newcommand{\Rd}{\mathbb{R}^d}
\newcommand{\Sph}{\mathbb{S}^2}
\newcommand{\rinf}{\rho_\infty}

\allowdisplaybreaks
\title{Convergence of diffusion synthetic acceleration\\ in several space dimensions}
\author{%
    Matthias Schlottbom%
    \thanks{Department of Applied Mathematics, University of Twente, P.O. Box 217, 7500 AE Enschede, The Netherlands.
    {\small\textit{e-mail}:} {\small \texttt{m.schlottbom@utwente.nl}},
    {\small ORCID:} {\small \texttt{0000-0002-2527-6498}}}}
\date{}

\begin{document}
\maketitle

\begin{abstract}
We investigate the convergence of source iteration with diffusion synthetic acceleration at the continuous level for radiative transfer problems with isotropic scattering and inflow boundary conditions.
For constant total cross section, we show that the spectral radius on every bounded convex domain in up to three space dimensions is strictly smaller than the rate obtained by Fourier analysis for an infinite homogeneous medium.
This holds also for spatially varying scattering cross sections, and the spectral radius is bounded by $0.2247$ times an upper bound for the scattering ratio.
The main observation is that the boundary term in the even-parity formulation equals the minimum energy of an extension to a purely absorbing exterior, which allows us to compare the convergence rate on a bounded domain with that for an infinite homogeneous medium.
For homogeneous media, we also show that the rate obtained by Fourier analysis is the optimal bound uniformly in the domain.
For constant total cross section, the bounds for corrections by spherical harmonics of even degree at most $N$ decay like $1/N$.
As a byproduct, we obtain a coercivity estimate uniform in the scattering ratio up to one, whose constant is of optimal order $\sigma_t^{-2}$ for pure scattering as $\sigma_t\to\infty$ on a fixed domain.
For variable total cross section with positive lower and upper bounds, the spectral radius is strictly smaller than the upper bound for the scattering ratio, with an explicit bound in terms of the ratio of these bounds.
\end{abstract}



\section{Introduction}

Source iteration is one of the standard methods for the numerical solution of radiative transfer problems arising, e.g., in neutron transport and radiative heat transfer~\cite{LewisMiller84,Modest}.
Here, we investigate the convergence of an accelerated variant of this method.
We consider the stationary monoenergetic problem with isotropic scattering and inflow boundary conditions
\begin{subequations}\label{eq:rtebc}
\begin{align}
  s\cdot\nabla \Psi(r,s)+\sigt(r)\,\Psi(r,s)&=\sigs(r)\,\PP \Psi(r)+q(r,s)
  &&\text{for }r\in\Om,\ s\in\Sph,\label{eq:rte}\\
  \Psi(r,s)&=\Psi_{\mathrm{in}}(r,s) &&\text{for }r\in\dOm,\ s\cdot\nu(r)<0.\label{eq:bc}
\end{align}
\end{subequations}
Here $\Psi(r,s)$ denotes the angular flux at position $r\in\Om$ in direction $s\in\Sph$, $\nu$ is the outward unit normal to $\dOm$, and $q$ and $\Psi_{\mathrm{in}}$ are given sources.
The coefficients $\sigt$ and $\sigs$ are the total and scattering cross sections, respectively, and
\[
  \PP\Psi(r)=\frac{1}{4\pi}\int_{\Sph}\Psi(r,s)\ds
\]
is the scalar flux.
In a source iteration, the scalar flux on the right-hand side of~\eqref{eq:rte} is taken from the previous iterate.
Each step thus amounts to the solution of a transport problem without scattering, which can be accomplished by integration along characteristics.
In the following, we refer to this step as a transport sweep.

We assume $0\le\sigs\le c\sigt$ with $0<c\le1$, i.e., the scattering ratio $\sigs/\sigt$ is at most $c$.
Then the error in the scalar flux after one sweep is bounded by $c$ times the previous error in the weighted norm $\|\eta\|_{\sigs}=\big(\int_\Om\sigs|\eta|^2\,\mathrm dr\big)^{1/2}$ of scalar fluxes $\eta$.
For $c$ close to one and optically thick media, convergence of the iteration can be slow.
A substantial improvement can be obtained by computing a correction to the scalar flux from a diffusion problem after each sweep.
This procedure is known as diffusion synthetic acceleration (DSA)~\cite{Kopp1963,Alcouffe1977}.
We refer to~\cite{AdamsLarsen02} for a comprehensive review.

For an infinite homogeneous medium with scattering ratio $c$, Fourier analysis yields a convergence rate $\rinf(c)\le0.2247\,c$ for DSA~\cite[Sec.~II.B]{AdamsLarsen02}; see also~\cite{GelbardHageman1969,Larsen1982}.
A similar analysis is possible for homogeneous boxes with periodic~\cite[Sec.~I.F]{AdamsLarsen02} or reflecting~\cite[App.]{GelbardHageman1969} boundary conditions.
Inflow boundary conditions such as~\eqref{eq:bc} are not covered by these analyses, and it is not clear whether the resulting estimate applies to problem~\eqref{eq:rtebc}.

For heterogeneous slabs, the bound $\rinf(c)$ was established in~\cite[Thm.~4.10]{SchlottbomSlab} by constructing an appropriate weighted angular average.
The proof relies on an estimate for the derivative of this average in terms of the streaming derivative, which does not carry over to several space dimensions.
The source iteration bound $c$ for DSA with inflow boundary conditions was established for slabs in~\cite[Thm.~3.6]{palii2020convergent}, and the proof carries over to several space dimensions~\cite[Rem.~3.7]{palii2020convergent}.
For the subspace corrections of~\cite{DPS2022}, the source iteration bound $c$ holds as well in several space dimensions.
For a related acceleration based on residual minimization, we refer to~\cite{BardinSchlottbom2025}.
Discretized iterations have been investigated, e.g., in the diffusion limit~\cite{AshbyEtAl1995,CallooEvansMadiotPryer2026b,Haut2020} and for heterogeneous media~\cite[Sec.~6.3]{palii2020convergent},~\cite[Table~I and Sec.~II.E]{Warsa_2004}.
For well-posedness and estimates in other norms, we refer to~\cite{BalJollivet2008,EggerSchlottbom14,EggerSchlottbom2014Lp} and, for scaled least-squares formulations, to~\cite{AustinManteuffel2006,ManteuffelRessel1998,ManResSta00}.
To our knowledge, the bound $\rinf(c)$ has not been established for DSA with inflow boundary conditions in several space dimensions.

We study the iteration without discretization in space and angle.
Our first main result concerns constant total cross section.
Let $\Om\subset\Rd$, $d=1,2,3$, be bounded and convex, and let $\sigt>0$ be constant.
For any scattering cross section $0\le\sigs\le c\sigt$, the spectral radius of the error propagation operator $\mathcal G_0$ of DSA satisfies
\[
  \rho(\mathcal G_0)<\rinf(c)\le0.2247\,c.
\]
For the corrections of~\cite{DPS2022} by even spherical harmonics of degree at most $N$, with error propagation operator $\mathcal G_N$, we show $\rho(\mathcal G_N)<\rho_{\infty,N}(c)$, where $\rho_{\infty,N}(c)$ is the infinite-medium rate of the iteration with this correction, i.e., the rate obtained by Fourier analysis for an infinite homogeneous medium.
For $c=1$, which includes pure scattering, i.e., $\sigs=\sigt$, the proof also yields a coercivity estimate.
Our second main result concerns variable total cross section, for which the Fourier analysis no longer applies.
If $0\le\sigs\le c\sigt$ and $K$ is the contrast of $\sigt$, i.e., the ratio of its bounds, then
\[
  \rho(\mathcal G_0)\le\min\big\{F_K(\rinf(c)),\,c\,F_K(\rinf(1))\big\}<c,\qquad F_K(\rr)=\Big(\frac{\sqrt\rr+\beta}{1+\beta\sqrt\rr}\Big)^2,\quad\beta=\frac{K-1}{K+1}.
\]

In our analysis, we use the even-parity formulation, a variational problem for the even part of $\Psi$ in which the inflow condition becomes a boundary term.
Both results rest on the variational criterion of~\cite[Sec.~3]{SchlottbomSlab} for the rate, which states that $\rho(\mathcal G_0)\le\rr$ if and only if
\[
 X(f)\le\rr Z(f)+(1-\rr)X_0(f)
\]
for all scattering sources $f=\sigs\eta$.
Here $X(f)$ denotes the energy of the angular flux computed by a transport sweep with source $f$, $X_0(f)$ that of its best approximation by functions constant in angle, and $Z(f)=\|\eta\|_{\sigs}^2$.
We derive this characterization from a quadratic energy of a scalar and an angular flux, minimized over the space in which the correction is computed, which we call the reduced energy.
DSA is an alternating minimization of the reduced energy, and $\rho(\mathcal G_0)^{1/2}$ is the constant in a strengthened Cauchy--Schwarz inequality between scalar and angular fluxes, as for two-level methods~\cite{EijkhoutVassilevski1991}.
Reversing the sign of the angular flux changes only the coupling term of the two fluxes in the reduced energy.
We add an equivalent characterization that compares the reduced energy before and after this reversal, which we use for variable total cross section.
Comparing two problems thus reduces to comparing $X$, $X_0$, and $Z$, or the reduced energies.
\begin{enumerate}[label=(\roman*),leftmargin=*,widest=ii,align=left]
\item \emph{Constant total cross section.}
We extend the angular flux into a purely absorbing exterior along characteristics~\cite{GolseLionsPerthameSentis1988,egger2019}.
The energy of the extension in the exterior equals the boundary term of the even-parity formulation and is minimal among all extensions.
Hence, if the source $f$ is extended by zero to the whole space, $X$ does not change and $X_0$ does not increase.
Since $Z$ does not increase if $\sigs$ increases, a heterogeneous $\sigs\le c\sigt$ can be replaced by the constant $c\sigt$.
The inequality thus carries over from the whole space, where it is verified by Fourier analysis.

\item \emph{Variable total cross section.}
Since the rate does not decrease if $\sigs$ increases, we first reduce to constant scattering ratio.
The reduced energies for such a medium and for a homogeneous medium on the same domain then differ at most by the factors $K^{\pm1/2}$.
The equivalent characterization and a generalized Wielandt inequality~\cite{BauerHouseholder1960} then give a bound in terms of the bound for the homogeneous medium and $K$.
\end{enumerate}

Further results concern the quality of these bounds and their dependence on $N$.
For homogeneous media, the bound $\rinf(c)$ cannot be improved uniformly in the domain: for constant scattering ratio, a plane wave of suitable frequency, cut off to a ball in $\Om$, shows that $\rinf(c)-\rho(\mathcal G_0)$ is at most of order $T^{-2}$, where $T$ is the optical inradius of $\Om$, i.e., $\sigt$ times the radius of the largest ball contained in $\Om$.
The rates $\rho_{\infty,N}(1)$ have been tabulated for small degrees in slab geometry~\cite[Table~I]{MillerLarsen1986}, and we show that $\rho_{\infty,N}(c)$ decays like $c/N$ by representing them through the error of a best approximation in the angular variable.
In particular, for constant total cross section, the corresponding spectral radius satisfies $\rho(\mathcal G_N)\le0.44\,c/N$ for even $N\ge2$.
We also discuss computations in the literature indicating that $\rinf(c)$ is not a bound for variable total cross section in several space dimensions, and conforming discretizations of the sweep.

The remainder of the paper is organized as follows.
Section~\ref{sec:setting} recalls the even-parity formulation and the DSA iteration and derives the criterion of~\cite{SchlottbomSlab} from the reduced energy, together with two equivalent forms.
Section~\ref{sec:constant} proves the first main result with a nonstrict inequality, together with the coercivity estimate, and Section~\ref{sec:contrast} proves the second.
Section~\ref{sec:sharp} shows that the first inequality is strict and that the bound is optimal uniformly in the domain for constant scattering ratio.
Section~\ref{sec:orderN} analyzes the dependence on the degree of the correction space, and Section~\ref{sec:open} summarizes the results and lists open questions.

\section{Variational characterization of the rate}\label{sec:setting}

\subsection{Notation}

Functions depend on the position $r$ and the direction $s\in\Sph$, and the angular average $\PP$ defined in the introduction acts on $s$.
As usual, a slab or a two-dimensional problem is understood as the three-dimensional problem on a domain that is invariant under translation in two or one coordinates, respectively~\cite{CaseZweifel67}.
The spatial domain $\Om$ of the lower-dimensional problem is then a subset of $\Rd$ with $d\in\{1,2,3\}$, while $s$ still ranges over $\Sph$.
We identify $\Rd$ with the subspace of $\mathbb{R}^3$ spanned by the first $d$ unit vectors and denote by $s_\parallel=(s_1,\dots,s_d)$ the orthogonal projection of $s\in\Sph$ onto $\Rd$.
Throughout, $\nabla$ is the gradient with respect to $r\in\Rd$, and $\nu\in\Rd$ is the outward unit normal of $\Om$.
We write $s\cdot\nabla=s_\parallel\cdot\nabla$ and $s\cdot\nu=s_\parallel\cdot\nu$, which agree with the three-dimensional expressions for functions that do not depend on the suppressed coordinates.
The angular average satisfies, for $1\le i,j\le d$ and every unit vector $e\in\Rd$,
\begin{equation}\label{eq:moments}
  \PP(s_is_j)=\tfrac13\delta_{ij},\qquad \PP(|s\cdot e|)=\tfrac12 .
\end{equation}

For an open set $U\subset\Rd$ and functions on $U\times\Sph$, we use the inner product $(u,v)_U=\int_U\PP(u\overline v)\,\mathrm dr$ with the norm $\|u\|_U=(u,u)_U^{1/2}$.
We omit the subscript for $U=\Om$, and also for $U=\Rd$ when the functions are defined on $\Rd$.
Functions on $\Om$ are identified with their extensions to $\Om\times\Sph$ that are constant in $s$.
On the boundary, we write $\langle u,v\rangle_{\dOm}=\int_{\dOm}\PP(u\overline v)\,\mathrm dS$.
All function spaces are complex, and inner products and forms are conjugate-linear in the second argument.

\subsection{Spaces and forms}\label{sec:forms}

Unless stated otherwise, we impose the following conditions.
\begin{itemize}
\item[(A1)] The domain $\Om\subset\Rd$ is bounded and convex.
\item[(A2)] The total cross section satisfies $\sigma_-\le\sigt\le\sigma_+$ a.e.\ for constants $0<\sigma_-\le\sigma_+$.
\item[(A3)] The scattering cross section satisfies $0\le\sigs\le c\sigt$ a.e.\ for some $c\in(0,1]$, and $\sigs\not\equiv0$.
\end{itemize}
Convexity is used only for the extension along characteristics in Section~\ref{sec:J}.
Condition (A2) ensures that the transport sweep is well defined, and (A3) states that the scattering ratio $\sigs/\sigt$ is at most $c$.
The case $\sigs\equiv0$ is excluded, since then a single sweep gives the exact solution.

Since $\sigs=0$ is allowed on open sets, we consider scalar fluxes $\eta$ in the weighted space $L^2(\Om;\sigs\,\mathrm dr)$ with the inner product $(\sigs\,\cdot,\cdot)$ and the norm $\|\eta\|_{\sigs}=(\sigs\eta,\eta)^{1/2}$, in which functions that agree almost everywhere on $\{\sigs>0\}$ are identified.
Since $\sigs$ is bounded, we have $\sigs\eta\in L^2(\Om)$ for $\eta\in L^2(\Om;\sigs\,\mathrm dr)$.
We denote the identity by $\mathcal I$ and the induced operator norm also by $\|\cdot\|_{\sigs}$.

Functions $v$ with $v,s\cdot\nabla v\in L^2(\Om\times\Sph)$ are absolutely continuous along almost every characteristic and have well-defined traces on $\dOm$~\cite{Agoshkov98}.
We consider the space of even functions
\[
  \Wp=\Big\{v\in L^2(\Om\times\Sph):\ v(r,-s)=v(r,s),\
     s\cdot\nabla v\in L^2(\Om\times\Sph),\ v|_{\dOm}\in L^2(\dOm\times\Sph;|s\cdot\nu|)\Big\}.
\]
By (A2), $\Wp$ is a Hilbert space with the inner product given by the transport form
\begin{equation}\label{eq:b}
  b(v,w) = \Big(\frac{1}{\sigt}\,s\cdot\nabla v,\ s\cdot\nabla w\Big)
            + \big\langle |s\cdot\nu|\,v,\ w\big\rangle_{\dOm} + (\sigt v,w),
\end{equation}
which consists of the streaming, boundary, and collision terms.
We refer to the elements of $\Wp$ as angular fluxes.
Throughout, $W$ and $W_\star$ denote closed subspaces of $\Wp$.
We write $\|v\|_b=b(v,v)^{1/2}$ and denote by $\Pi^b_W$ the $b$-orthogonal projection onto $W$.
For $f\in L^2(\Om)$, the problem
\begin{equation}\label{eq:EL}
  \text{find }v\in W:\quad b(v,w)=(f,\PP w)\qquad\text{for all }w\in W
\end{equation}
has a unique solution by the Riesz representation theorem.
For $W=\Wp$, we denote the solution by $z_f$; it is the even part of the angular flux of the transport problem without scattering for the isotropic source $f$.
By Galerkin orthogonality, the solution of~\eqref{eq:EL} on $W$ is $\Pi^b_Wz_f$.

To formulate the even-parity equations, we define $a=b-k$ with the scattering form
\begin{equation}\label{eq:k}
  k(v,w) = (\sigs\,\PP v,\ \PP w),\qquad v,w\in\Wp.
\end{equation}
Moreover, we denote by $q^\pm(r,s)=\frac12(q(r,s)\pm q(r,-s))$ the even and odd parts of the source $q\in L^2(\Om\times\Sph)$.
By eliminating the odd part of the angular flux in~\eqref{eq:rtebc}, we arrive at the following variational problem~\cite[Chs.~7--8]{Ackroyd98},~\cite[Sec.~6-2]{LewisMiller84},~\cite{EggerSchlottbom14}.
Find $u\in\Wp$ such that
\begin{equation}\label{eq:evenparity}
  a(u,w)=\ell(w)\quad\text{for all }w\in\Wp,\qquad \ell(w)=(q^+,w)+\Big(\frac{q^-}{\sigt},\ s\cdot\nabla w\Big)+2\big\langle|s\cdot\nu|\,\Psi_{\mathrm{in}},w\big\rangle_{\dOm},
\end{equation}
where $\Psi_{\mathrm{in}}\in L^2(\dOm\times\Sph;|s\cdot\nu|)$ is extended by zero to the directions with $s\cdot\nu\ge0$.
Here $u$ is the even part of $\Psi$, so that $\PP u=\PP\Psi$, and $(q^--s\cdot\nabla u)/\sigt$ is the odd part of $\Psi$.
Therefore,~\eqref{eq:evenparity} is equivalent to~\eqref{eq:rtebc}~\cite{EggerSchlottbom14}.

The well-posedness of~\eqref{eq:evenparity} requires coercivity of $a$.
We define the coercivity constant of $a$ relative to $b$ on $W_\star$ by
\[
  \alpha_\star=\inf_{0\ne v\in W_\star}\frac{a(v,v)}{b(v,v)},
\]
and we set $\alpha_\star=1$ for $W_\star=\{0\}$.
Here and below, a quantity defined for $W_\star$ carries the subscript $W$ if $W_\star$ is replaced by $W$, and no subscript for $W=\Wp$; e.g., $\alpha=\alpha_{\Wp}$ and $\Pi^b_\star=\Pi^b_{W_\star}$.
Since $\sigs\le c\sigt$, Jensen's inequality $|\PP v|^2\le\PP(|v|^2)$ yields
\begin{equation}\label{eq:ab}
  k(v,v)\le c\,(\sigt\PP v,\PP v)\le c\,(\sigt v,v)\le c\,b(v,v)\qquad\text{for all }v\in\Wp,
\end{equation}
and hence $a\ge(1-c)\,b$ and $\alpha_\star\ge\alpha\ge1-c$.
We write $\|v\|_a=a(v,v)^{1/2}$ for the seminorm induced by $a$, which is a norm if $\alpha>0$.
By the Lax--Milgram theorem,~\eqref{eq:evenparity} is well posed if $\alpha>0$, in particular if $c<1$.
Similarly, if $\alpha_\star>0$, the $a$-orthogonal projection $\Pi^a_\star\colon\Wp\to W_\star$, defined by $a(\Pi^a_\star v,w)=a(v,w)$ for all $w\in W_\star$, is well defined.

\begin{remark}[coercivity]\label{rem:coercivity}
For $c=1$, coercivity does not follow from~\eqref{eq:ab}, and we assume $\alpha_\star>0$ in the general results below.
This assertion is verified for constant $\sigt$ in Corollary~\ref{cor:c1} and for variable $\sigt$ in Theorem~\ref{thm:contrast}, by arguments that do not assume it.
\end{remark}

\subsection{The DSA iteration}\label{sec:dsa}

Given an approximation $\eta^i$ of the scalar flux $\PP u$, one step of DSA with the correction space $W_\star$ consists of the transport sweep
\[
  \text{find }u^{i+1/2}\in\Wp:\quad b(u^{i+1/2},w)=(\sigs\eta^i,\PP w)+\ell(w)\qquad\text{for all }w\in\Wp,
\]
followed by the correction
\[
  \text{find }\chi^i\in W_\star:\quad a(\chi^i,w)=\big(\sigs(\PP u^{i+1/2}-\eta^i),\PP w\big)\qquad\text{for all }w\in W_\star,
\]
and the update $\eta^{i+1}=\PP u^{i+1/2}+\PP\chi^i$.
For $W_\star=\{0\}$, there is no correction, and DSA reduces to the source iteration $\eta^{i+1}=\PP u^{i+1/2}$.
For classical DSA, $W_\star$ consists of the functions in $\Wp$ that do not depend on $s$, and the correction is a diffusion problem.

Let $\alpha>0$, so that~\eqref{eq:evenparity} has a unique solution $u$.
We denote the errors of the scalar fluxes by $\varepsilon^i=\PP u-\eta^i$ and those of the angular fluxes by $e^{i+1/2}=u-u^{i+1/2}$ and $e^{i+1}=e^{i+1/2}-\chi^i$, so that $\varepsilon^{i+1}=\PP e^{i+1}$.
The following error representation underlies the proof of convergence with rate $c$ for $c<1$ in~\cite[Sec.~3]{palii2020convergent}; we recover this bound in Theorem~\ref{thm:rate}.

\begin{proposition}[error propagation]\label{prop:error}
Suppose $\alpha>0$.
Then the error of the sweep is $e^{i+1/2}=z_{\sigs\varepsilon^i}$, the solution of~\eqref{eq:EL} on $\Wp$ for $f=\sigs\varepsilon^i$, and $\chi^i=\Pi^a_\star e^{i+1/2}$.
Hence, $\chi^i$ is a best approximation of $e^{i+1/2}$ in $W_\star$ with respect to the $a$-seminorm, and the corrected error $e^{i+1}=(\mathcal I-\Pi^a_\star)e^{i+1/2}$ satisfies
\begin{equation}\label{eq:abest}
  \|e^{i+1}\|_a=\min_{\chi\in W_\star}\|e^{i+1/2}-\chi\|_a ,
\end{equation}
and $\varepsilon^{i+1}=\mathcal G_\star\varepsilon^i$ with the error propagation operator
\begin{equation}\label{eq:G}
  \mathcal G_\star\eta=\PP(\mathcal I-\Pi^a_\star)z_{\sigs\eta}.
\end{equation}
\end{proposition}

\begin{proof}
Since $a=b-k$, equation~\eqref{eq:evenparity} reads $b(u,w)=(\sigs\PP u,\PP w)+\ell(w)$.
Subtracting the transport sweep gives $b(e^{i+1/2},w)=(\sigs\varepsilon^i,\PP w)$ for all $w\in\Wp$, i.e., $e^{i+1/2}=z_{\sigs\varepsilon^i}$.
Subtracting $k(e^{i+1/2},w)$, we obtain the error equation
\[
  a(e^{i+1/2},w)=\big(\sigs(\varepsilon^i-\PP e^{i+1/2}),\PP w\big)\qquad\text{for all }w\in\Wp,
\]
where $\varepsilon^i-\PP e^{i+1/2}=\PP u^{i+1/2}-\eta^i$.
The correction thus reads $a(\chi^i,w)=a(e^{i+1/2},w)$ for all $w\in W_\star$, i.e., $\chi^i=\Pi^a_\star e^{i+1/2}$, and~\eqref{eq:abest} follows from the $a$-orthogonality of $\Pi^a_\star$.
Finally, $\varepsilon^{i+1}=\PP e^{i+1}=\PP(\mathcal I-\Pi^a_\star)e^{i+1/2}$.
\end{proof}

The operator $\mathcal G_\star$ in~\eqref{eq:G} is defined whenever $\alpha_\star>0$, and we denote by $\rho(\mathcal G_\star)$ its spectral radius on $L^2(\Om;\sigs\,\mathrm{d}r)$.
For $W_\star=\{0\}$, the operator $\mathcal G_\star$ is the error propagation operator $\mathcal S\eta=\PP z_{\sigs\eta}$ of the source iteration.

\subsection{Characterization of the rate}\label{sec:criterion}

To improve on the bound $c$, we relate the best approximation~\eqref{eq:abest} of the sweep error in the $a$-seminorm to its best approximation in the $b$-norm, cf.~\cite[Rem.~3.9]{palii2020convergent}.
This leads to a characterization of $\rho(\mathcal G_\star)$ by an inequality between energy functionals, which allows us to compare the rate with that of a whole-space problem and with that for other coefficients.
Let
\[
  \mathcal A(\sigs)=\{\sigs\eta:\ \eta\in L^2(\Om;\sigs\,\mathrm dr)\}
\]
denote the set of admissible scattering sources.
Thus $f\in\mathcal A(\sigs)$ if and only if $f=0$ where $\sigs=0$ and $\int_{\{\sigs>0\}}|f|^2/\sigs\,\mathrm dr<\infty$.
Since $\sigs$ is bounded, $\mathcal A(\sigs)\subset L^2(\Om)$.
For $f=\sigs\eta\in\mathcal A(\sigs)$, we define
\begin{equation}\label{eq:Z}
  Z(f)=\int_{\{\sigs>0\}}\frac{|f|^2}{\sigs}\,\mathrm dr=\|\eta\|_{\sigs}^2 ,
\end{equation}
and for $f\in L^2(\Om)$, we define
\begin{equation}\label{eq:XYm}
  X_W(f)=\sup_{v\in W}\big[2\operatorname{Re}(f,\PP v)-b(v,v)\big].
\end{equation}
In particular, $X=X_{\Wp}$ and $X_\star=X_{W_\star}$.
Since $b$ involves $\sigt$ only, $X$ and $X_\star$ do not depend on $\sigs$, and $W_\star\subset\Wp$ yields $X_\star\le X$.
For $W\ne\{0\}$ and $f\in L^2(\Om)$, we recall standard facts on the Ritz--Galerkin method for the energy in~\eqref{eq:XYm}; see, e.g.,~\cite[Ch.~II, Thm.~2.2 and \S4]{Braess2007}.
For $v\in W$, we have $(f,\PP v)=b(z_f,v)=b(\Pi^b_Wz_f,v)$, and completing the square yields
\[
  2\operatorname{Re}(f,\PP v)-b(v,v)=\|\Pi^b_Wz_f\|_b^2-\|v-\Pi^b_Wz_f\|_b^2\qquad\text{for all }v\in W.
\]
Hence, the supremum in~\eqref{eq:XYm} is attained at $v=\Pi^b_Wz_f$, and the Cauchy--Schwarz inequality gives
\begin{equation}\label{eq:XWformula}
  X_W(f)=\|\Pi^b_Wz_f\|_b^2=(f,\PP\Pi^b_Wz_f)=\sup_{0\ne v\in W}\frac{|(f,\PP v)|^2}{b(v,v)}.
\end{equation}
In particular, $X(f)=\|z_f\|_b^2$ is the energy of the angular flux $z_f$, and the Pythagorean identity gives
\begin{equation}\label{eq:bestapprox}
  X(f)-X_W(f)=\|(\mathcal I-\Pi^b_W)z_f\|_b^2=\min_{w\in W}\|z_f-w\|_b^2 .
\end{equation}

For $\eta,\eta'\in L^2(\Om;\sigs\,\mathrm dr)$, we set
\begin{equation}\label{eq:MW}
  m_W(\eta,\eta')=(\sigs\eta,\eta')-b(\Pi^b_Wz_{\sigs\eta},\Pi^b_Wz_{\sigs\eta'}),\qquad
  M_W(\eta)=m_W(\eta,\eta),
\end{equation}
so that $M_W(\eta)=Z(\sigs\eta)-X_W(\sigs\eta)$ by~\eqref{eq:XWformula}.
By~\eqref{eq:Z} and~\eqref{eq:XYm}, $M_W$ is the minimum over $W$ of the energy $E$ of the scalar flux $\eta$ and the angular flux $v\in\Wp$,
\begin{equation}\label{eq:ME}
  M_W(\eta)=\min_{v\in W}E(\eta,v),\qquad E(\eta,v)=\|\eta-\PP v\|_{\sigs}^2+a(v,v)=Z(\sigs\eta)-2\operatorname{Re}(\sigs\eta,\PP v)+b(v,v),
\end{equation}
where the last identity follows from $\|\PP v\|_{\sigs}^2=k(v,v)$ and $a=b-k$.
The next result shows that $m_W$ is an inner product on $L^2(\Om;\sigs\,\mathrm dr)$ whose norm is equivalent to $\|\cdot\|_{\sigs}$ if $\alpha_W>0$.

\begin{lemma}[bounds for $M_W$]\label{lem:joint}
Let $W\subset\Wp$ be a closed subspace.
Then
\[
  \alpha_W\|\eta\|_{\sigs}^2\le M_W(\eta)\le\|\eta\|_{\sigs}^2\qquad\text{for all }\eta\in L^2(\Om;\sigs\,\mathrm dr),
\]
where the constant $\alpha_W$ is optimal.
Moreover, $\mathcal S$ is self-adjoint and nonnegative on $L^2(\Om;\sigs\,\mathrm dr)$ with $(\sigs\mathcal S\eta,\eta)=X(\sigs\eta)$, and $\|\mathcal S\|_{\sigs}=1-\alpha\le c$.
\end{lemma}

\begin{proof}
For $W=\{0\}$, we have $M_W(\eta)=\|\eta\|_{\sigs}^2$ and $\alpha_W=1$.
Otherwise,~\eqref{eq:XWformula} gives $X_W(\sigs\eta)=\sup_{0\ne v\in W}|(\sigs\eta,\PP v)|^2/b(v,v)$.
For fixed $v$, the supremum of $|(\sigs\eta,\PP v)|^2$ over $\|\eta\|_{\sigs}=1$ is $\|\PP v\|_{\sigs}^2=k(v,v)$.
Exchanging the two suprema, we obtain
\[
  \sup_{\|\eta\|_{\sigs}=1}X_W(\sigs\eta)=\sup_{0\ne v\in W}\ \sup_{\|\eta\|_{\sigs}=1}\frac{|(\sigs\eta,\PP v)|^2}{b(v,v)}=\sup_{0\ne v\in W}\frac{k(v,v)}{b(v,v)}=1-\alpha_W .
\]
Since $M_W=Z-X_W$ with $Z(\sigs\eta)=\|\eta\|_{\sigs}^2$ and $X_W\ge0$, this proves the first statement.
By~\eqref{eq:EL}, $(\sigs\mathcal S\eta,\eta')=b(z_{\sigs\eta},z_{\sigs\eta'})$, which is Hermitian and equals $X(\sigs\eta)$ for $\eta'=\eta$.
Hence, $\|\mathcal S\|_{\sigs}=\sup_{\|\eta\|_{\sigs}=1}X(\sigs\eta)$, which is $1-\alpha$ by the first part of the proof for $W=\Wp$ and at most $c$ by~\eqref{eq:ab}.
\end{proof}

By Proposition~\ref{prop:error}, the correction replaces $e^{i+1/2}$ by the element $e^{i+1}$ of minimal $a$-seminorm in the coset $e^{i+1/2}+W_\star$.
The new errors thus depend on $e^{i+1/2}$ only through its coset in the quotient space $\Wp/W_\star$, and we compare the minimal $a$-seminorm and the minimal $b$-norm in a coset.
For $\alpha_\star>0$ and $v\in\Wp$, we write $v_b=(\mathcal I-\Pi^b_\star)v$ and $v_a=(\mathcal I-\Pi^a_\star)v$.
Since $\Pi^b_\star v$ and $\Pi^a_\star v$ belong to $W_\star$, we have $v+W_\star=v_b+W_\star=v_a+W_\star$, and $v_b$ and $v_a$ are the elements of $v+W_\star$ of minimal $b$-norm and minimal $a$-seminorm, respectively.
We call
\[
  E_\star(\eta,v)=\min_{\chi\in W_\star}E(\eta,v-\chi),\qquad\eta\in L^2(\Om;\sigs\,\mathrm dr),\ v\in\Wp,
\]
the reduced energy.
It depends on $v$ only through the coset $v+W_\star$; in particular, $E_\star(\eta,v)=E_\star(\eta,v_b)=E_\star(\eta,v_a)$.
The next lemma evaluates $E_\star$ in two ways, through $v_b$ and through $v_a$.

\begin{lemma}[reduced energy]\label{lem:reduced}
Suppose $\alpha_\star>0$, and let $\eta\in L^2(\Om;\sigs\,\mathrm dr)$ and $v\in\Wp$.
Then
\begin{align}
  E_\star(\eta,v)&=M_\star(\eta)-2\operatorname{Re}(\sigs\eta,\PP v_b)+\|v_b\|_b^2, \label{eq:Eb}\\
  E_\star(\eta,v)&=\|v_a\|_a^2+M_\star(\eta-\PP v_a). \label{eq:Ec}
\end{align}
In particular,
\begin{equation}\label{eq:EA}
  \|v_b\|_b^2=\|v_a\|_a^2+M_\star(\PP v_a)
  \qquad\text{and}\qquad
  (\sigs\eta,\PP v_b)=m_\star(\eta,\PP v_a).
\end{equation}
Moreover, the minimum of $E_\star(\eta,\cdot)$ over $\Wp$ is $M(\eta)$ and is attained exactly on $z_{\sigs\eta}+W_\star$, and the minimum of $E_\star(\cdot,v)$ is $\|v_a\|_a^2$ and is attained only at $\PP v_a$.
\end{lemma}

\begin{proof}
Since $E_\star(\eta,v)=E_\star(\eta,v_b)$, we insert $v_b+\chi$ with $\chi\in W_\star$ into the last expression in~\eqref{eq:ME}.
Because $b(v_b,\chi)=0$, this gives $E(\eta,v_b+\chi)=E(\eta,\chi)-2\operatorname{Re}(\sigs\eta,\PP v_b)+\|v_b\|_b^2$, and the minimum over $\chi$ gives~\eqref{eq:Eb} by~\eqref{eq:ME}.
Similarly, $E_\star(\eta,v)=E_\star(\eta,v_a)$, and inserting $v_a+\chi$ into the first expression in~\eqref{eq:ME} gives $E(\eta,v_a+\chi)=E(\eta-\PP v_a,\chi)+\|v_a\|_a^2$, since $a(v_a,\chi)=0$.
The minimum over $\chi$ yields~\eqref{eq:Ec}.
For $\eta=0$, these give the first identity in~\eqref{eq:EA}, since $M_\star(0)=0$ and $M_\star(-\PP v_a)=M_\star(\PP v_a)$.
Comparing the terms of~\eqref{eq:Eb} and~\eqref{eq:Ec} that are linear in $\eta$ gives $\operatorname{Re}(\sigs\eta,\PP v_b)=\operatorname{Re}m_\star(\eta,\PP v_a)$, and replacing $\eta$ by $\mathrm i\eta$ gives the second identity.
For $f=\sigs\eta$, equation~\eqref{eq:EL} gives $(f,\PP v_b)=b((\mathcal I-\Pi^b_\star)z_f,v_b)$, so that~\eqref{eq:Eb} and~\eqref{eq:bestapprox} yield $E_\star(\eta,v)=M(\eta)+\|(\mathcal I-\Pi^b_\star)(v-z_f)\|_b^2$, which proves the statement on the minimum over $v$.
The statement on the minimum over $\eta$ follows from~\eqref{eq:Ec}, since $M_\star(\eta')\ge\alpha_\star\|\eta'\|_{\sigs}^2$ by Lemma~\ref{lem:joint}.
\end{proof}

For classical DSA in slab geometry, the self-adjointness of $\mathcal G_\star$, the quotient~\eqref{eq:quotient}, and the equivalence of (i) and (ii) in the following theorem are shown in~\cite[Sec.~3]{SchlottbomSlab}.
Reversing the sign of $v$ changes only the coupling term $-2\operatorname{Re}(\sigs\eta,\PP v_b)$ in~\eqref{eq:Eb}, so that statement (iv) bounds this term by the remaining two, as in a strengthened Cauchy--Schwarz inequality; see Remark~\ref{rem:twolevel}.
We use (iv) in Section~\ref{sec:contrast}, where values of $E_\star$ for different total cross sections are compared.

\begin{theorem}[characterization of the rate]\label{thm:rate}
Let $W_\star\subset\Wp$ be a closed subspace with $\alpha_\star>0$, and let $\rr\in[0,1]$.
Then $\mathcal G_\star$ is self-adjoint and nonnegative with respect to $m_\star$, $\rho(\mathcal G_\star)\le\|\mathcal S\|_{\sigs}\le c$,
\begin{equation}\label{eq:quotient}
  \rho(\mathcal G_\star)=\sup_{0\ne f\in\mathcal{A}(\sigs)}\frac{X(f)-X_\star(f)}{Z(f)-X_\star(f)},
\end{equation}
and the following are equivalent.
\begin{enumerate}
\item[(i)] $\rho(\mathcal G_\star)\le \rr$.
\item[(ii)] $X(f)\le \rr\,Z(f)+(1-\rr)\,X_\star(f)$ for all $f\in\mathcal{A}(\sigs)$ (the criterion for $\rr$).
\item[(iii)] $\min_{\chi\in W_\star}a(v-\chi,v-\chi)\ge(1-\rr)\min_{\chi\in W_\star}b(v-\chi,v-\chi)$ for all $v\in\Wp$.
\item[(iv)] $(1+\sqrt\rr)\,E_\star(\eta,-v)\ge(1-\sqrt\rr)\,E_\star(\eta,v)$ for all $\eta\in L^2(\Om;\sigs\,\mathrm dr)$ and $v\in\Wp$.
\end{enumerate}
\end{theorem}

\begin{proof}
For $\eta,\eta'\in L^2(\Om;\sigs\,\mathrm dr)$, the second identity in~\eqref{eq:EA} with $v=z_{\sigs\eta'}$ and~\eqref{eq:G} give
\[
  m_\star(\eta,\mathcal G_\star\eta')=\big(\sigs\eta,\PP(\mathcal I-\Pi^b_\star)z_{\sigs\eta'}\big)=b\big((\mathcal I-\Pi^b_\star)z_{\sigs\eta},(\mathcal I-\Pi^b_\star)z_{\sigs\eta'}\big),
\]
where we used~\eqref{eq:EL} and the $b$-orthogonality of $\Pi^b_\star$.
Hence, $\mathcal G_\star$ is self-adjoint and nonnegative with respect to $m_\star$.
By Lemma~\ref{lem:joint}, $m_\star$ is an inner product on $L^2(\Om;\sigs\,\mathrm dr)$ that is equivalent to $(\sigs\cdot,\cdot)$.
Thus $\rho(\mathcal G_\star)$ is the supremum of the Rayleigh quotient $m_\star(\eta,\mathcal G_\star\eta)/M_\star(\eta)$, which equals the quotient in~\eqref{eq:quotient} with $f=\sigs\eta$ by~\eqref{eq:bestapprox}.
By~\eqref{eq:quotient}, (i) is equivalent to $X-X_\star\le\rr(Z-X_\star)$ on $\mathcal A(\sigs)$, which is (ii).
Since $X\le Z$, the quotient in~\eqref{eq:quotient} is nonincreasing in $X_\star$.
It is thus bounded by $X(f)/Z(f)\le\|\mathcal S\|_{\sigs}$, and $\|\mathcal S\|_{\sigs}\le c$ by Lemma~\ref{lem:joint}.

Each of the statements (ii)--(iv) holds for $\rr=0$ if and only if it holds for all $\rr\in(0,1]$, since its two sides depend monotonically and continuously on $\rr$.
We therefore let $\rr>0$ and set $\tau=\sqrt\rr$.
For $\eta\in L^2(\Om;\sigs\,\mathrm dr)$ and $v\in\Wp$, let $D(\eta,v)=\tau^2\big(M_\star(\eta)+\|v_b\|_b^2\big)+2\tau\operatorname{Re}(\sigs\eta,\PP v_b)$.
By~\eqref{eq:Eb}, $D$ has the three representations
\begin{align*}
  D(\eta,v)
  &=E_\star(\eta,-\tau v)-(1-\tau^2)M_\star(\eta)
  =E_\star(-\tau\eta,v)-(1-\tau^2)\|v_b\|_b^2\\
  &=\tfrac\tau2\big[(1+\tau)E_\star(\eta,-v)-(1-\tau)E_\star(\eta,v)\big].
\end{align*}
By Lemma~\ref{lem:reduced}, the minimum of the first representation over $v$ is $M(\eta)-(1-\rr)M_\star(\eta)$, and the minimum of the second over $\eta$ is $\|v_a\|_a^2-(1-\rr)\|v_b\|_b^2$.
Hence, $D\ge0$ is equivalent to (ii) by the first representation, to (iii) by the second, and to (iv) by the third.
\end{proof}

If $W_\star\ne\Wp$, statement (iii) gives the optimal lower bound $1-\rho(\mathcal G_\star)$ for $a$ relative to $b$ on the quotient space $\Wp/W_\star$, so that $a$ is coercive there whenever $\rho(\mathcal G_\star)<1$.
Since $\mathcal G_\star$ is self-adjoint with respect to $m_\star$, its operator norm induced by $m_\star$ is $\rho(\mathcal G_\star)$.
Together with $\alpha_\star\|\eta\|_{\sigs}^2\le M_\star(\eta)\le\|\eta\|_{\sigs}^2$ from Lemma~\ref{lem:joint}, the errors thus satisfy $\|\varepsilon^i\|_{\sigs}\le\alpha_\star^{-1/2}\rho(\mathcal G_\star)^i\|\varepsilon^0\|_{\sigs}$.

The following corollary gives a reverse bound to $\alpha\le\alpha_\star$ up to the factor $1-\rr$: if the criterion holds for some $\rr<1$, coercivity on the correction space implies coercivity on $\Wp$.
Its proof uses only Lemma~\ref{lem:joint} and does not assume $\alpha>0$.

\begin{corollary}[coercivity on $\Wp$]\label{cor:coercivity}
Let $\rr\in[0,1]$, and suppose that $X(f)\le\rr Z(f)+(1-\rr)X_\star(f)$ for all $f\in\mathcal A(\sigs)$.
Then $\alpha\ge(1-\rr)\,\alpha_\star$.
\end{corollary}

\begin{proof}
Since $M=Z-X$ and $M_\star=Z-X_\star$, the assumption states that $M(\eta)\ge(1-\rr)M_\star(\eta)\ge(1-\rr)\alpha_\star\|\eta\|_{\sigs}^2$ for all $\eta$, where we used Lemma~\ref{lem:joint} for $W_\star$.
Taking the infimum over $\|\eta\|_{\sigs}=1$, Lemma~\ref{lem:joint} for $\Wp$ gives $\alpha\ge(1-\rr)\alpha_\star$.
\end{proof}

The criterion~(ii) of Theorem~\ref{thm:rate} involves the scattering cross section only through $Z$ and the set $\mathcal A(\sigs)$ of admissible sources, and $Z$ does not increase if $\sigs$ increases.
This allows us to compare the rates for two scattering cross sections with the same total cross section.
We distinguish the two scattering cross sections, the correction spaces, and the associated quantities by the superscripts $(1)$ and $(2)$, e.g., $\sigs^{(1)}$, $W_\star^{(2)}$, and $\mathcal G_\star^{(1)}$.
If $\sigs^{(1)}\le t\,\sigs^{(2)}$ for some $t\in(0,1]$, then each $f\in\mathcal A(\sigs^{(1)})$ vanishes where $\sigs^{(1)}=0$ and hence where $\sigs^{(2)}=0$.
Moreover, $|f|^2/\sigs^{(2)}\le t\,|f|^2/\sigs^{(1)}$ on $\{\sigs^{(1)}>0\}$, and~\eqref{eq:Z} gives the inclusion and the bound
\begin{equation}\label{eq:Amono}
  \mathcal A(\sigs^{(1)})\subset\mathcal A(\sigs^{(2)}),\qquad Z^{(2)}(f)\le t\,Z^{(1)}(f)\quad\text{for all }f\in\mathcal A(\sigs^{(1)}).
\end{equation}

\begin{corollary}[monotonicity of the rate]\label{cor:mono}
Let (A1) and (A2) hold, and let $\sigs^{(1)}$ and $\sigs^{(2)}$ satisfy (A3) for the same $\sigt$, with $\sigs^{(1)}\le t\,\sigs^{(2)}$ for some $t\in(0,1]$.
Let $W_\star^{(1)}\supset W_\star^{(2)}$ be closed subspaces of $\Wp$ with $\alpha_\star^{(1)},\alpha_\star^{(2)}>0$.
Then $\rho(\mathcal G_\star^{(1)})\le t\,\rho(\mathcal G_\star^{(2)})$.
\end{corollary}

\begin{proof}
For $f\in\mathcal A(\sigs^{(1)})$, we have $f\in\mathcal A(\sigs^{(2)})$ and $Z^{(2)}(f)\le t Z^{(1)}(f)$ by~\eqref{eq:Amono}.
Moreover, $X$ does not depend on $\sigs$, and $0\le X_\star^{(2)}\le X_\star^{(1)}$ since $W_\star^{(2)}\subset W_\star^{(1)}$.
For $\rr=\rho(\mathcal G_\star^{(2)})$, Theorem~\ref{thm:rate} thus gives
\[
  X\le\rr\,Z^{(2)}+(1-\rr)\,X_\star^{(2)}\le t\rr\,Z^{(1)}+(1-t\rr)\,X_\star^{(1)},
\]
since $1-\rr\le1-t\rr$.
Another application of Theorem~\ref{thm:rate} completes the proof.
\end{proof}

\begin{remark}[alternating minimization and two-level methods]\label{rem:altmin}\label{rem:twolevel}
By Proposition~\ref{prop:error} and Lemma~\ref{lem:reduced}, the two steps of DSA minimize the reduced energy alternately in the angular and in the scalar flux,
\[
  e^{i+1/2}+W_\star=\operatorname*{argmin}_{v\in\Wp}E_\star(\varepsilon^i,v),\qquad
  \varepsilon^{i+1}=\operatorname*{argmin}_{\eta\in L^2(\Om;\sigs\,\mathrm dr)}E_\star(\eta,e^{i+1/2}).
\]
In the terminology of two-level methods, the transport sweep is the smoother and $W_\star$ is the coarse space.
Since $a\le b$, the smoothing property of~\cite{Yserentant1993} holds, and an approximation property $\|v_a\|_b^2\le C_H\|v_a\|_a^2$ for all $v\in\Wp$ implies statement (iii) of Theorem~\ref{thm:rate} with $1-\rr=1/C_H$.
Statement (iii) has the form of the sharp two-level estimate~\cite[Thm.~4.1]{FalgoutVassilevskiZikatanov2005},~\cite[Thm.~3.19]{Vassilevski2008}, with the norm of $b$ in place of the norm of the symmetrized smoother.
Moreover, by~\eqref{eq:Eb} and the proof of Theorem~\ref{thm:rate}, $\rho(\mathcal G_\star)^{1/2}$ is the smallest constant with $|(\sigs\eta,\PP v_b)|\le\rho(\mathcal G_\star)^{1/2}M_\star(\eta)^{1/2}\|v_b\|_b$ for all $\eta$ and $v$, i.e., a strengthened Cauchy--Schwarz constant~\cite{EijkhoutVassilevski1991}, cf.~\cite[Sec.~4.1]{FalgoutVassilevskiZikatanov2005}.
\end{remark}

\begin{remark}[conforming discretizations of the sweep]\label{rem:angle}
The comparison arguments also apply to conforming discretizations of the sweep.
Let $W\supset W_\star$, e.g., for the Galerkin approximation of the sweep by even spherical harmonics up to some degree, if $W_\star$ consists of even spherical harmonics of lower degree.
If $\Wp$ is replaced by $W$ in~\eqref{eq:evenparity}, in the sweep, and in the definitions of $\mathcal S$ and $X$, then the results of Section~\ref{sec:setting} hold with the same proofs, where Corollary~\ref{cor:mono} assumes the same transport space $W$, containing both correction spaces, for both iterations.
Since the functional $X_W$ does not exceed $X$, while $X_\star$ and $Z$ are unchanged, the criterion for $X$ implies that for $X_W$, and Theorem~\ref{thm:rate} shows that restricting the sweep to $W$ does not increase the rate.
Hence, the bounds of Theorems~\ref{thm:main} and~\ref{thm:contrast} below carry over to such discretizations.
\end{remark}

\section{Convergence for constant total cross section}\label{sec:constant}

For an open set $U\subset\Rd$, the space $\Wp(U)$ is defined as $\Wp$ with $U$ in place of $\Om$, where $\partial\Rd=\emptyset$.
For even $N\ge0$ and $U\in\{\Om,\Rd\}$, the correction spaces of~\cite[Sec.~3.4]{DPS2022} are
\[
  \Wp_N(U)=\{v\in\Wp(U):\ v(r,\cdot)\in\mathbb H_N\text{ for almost every }r\in U\},
\]
where $\mathbb H_N$ is spanned by the spherical harmonics of even degree at most $N$.
We write $\Wp_N=\Wp_N(\Om)$, so that $\Wp_0$ is the correction space of classical DSA and $\Wp_N\subset\Wp_{N+2}$.
In slab geometry, synthetic accelerations based on $P_L$ approximations are studied in~\cite{MillerLarsen1986}; related corrections by low-order angular approximations are angular multigrid~\cite{Morel1991} and transport synthetic acceleration~\cite{RamoneAdamsNowak1997}.
For $W_\star=\Wp_N$, we replace the subscript $\star$ by $N$; e.g., $\alpha_N$, $X_N$, and $\mathcal G_N$, so that $\mathcal G_0$ is the error propagation operator of classical DSA.
Throughout this section, we assume, in addition to (A1)--(A3), the following condition.
\begin{itemize}
\item[(A4)] The total cross section $\sigt>0$ is constant.
\end{itemize}
Provided $\alpha_N>0$, Theorem~\ref{thm:rate} shows that $\rho(\mathcal G_N)\le\rr$ for $\rr\in[0,1]$ if and only if
\begin{equation}\label{eq:criterion}
  \rr Z(f)+(1-\rr)X_N(f)-X(f)\ge0\qquad\text{for all }f\in\mathcal A(\sigs).
\end{equation}
We prove~\eqref{eq:criterion} for $\rr=\rho_{\infty,N}(c)$, the infinite-medium rate defined in~\eqref{eq:rhoinf} below, by comparison with the homogeneous problem on $\Rd$.

On $\Rd$, the transport form has no boundary term,
\[
  b^\infty(v,w)=\Big(\frac{1}{\sigt}\,s\cdot\nabla v,\ s\cdot\nabla w\Big)_{\Rd}+(\sigt v,w)_{\Rd},\qquad v,w\in\Wp(\Rd),
\]
and we mark the quantities on $\Rd$ by the superscript $\infty$.
The functionals $X^\infty$ and $X_N^\infty$ on $L^2(\Rd)$ are defined by~\eqref{eq:XYm} with $b^\infty$, $\Wp(\Rd)$, and $\Wp_N(\Rd)$ in place of $b$, $\Wp$, and $\Wp_N$.
For the scattering cross section $c\sigt$ on $\Rd$, every $f\in L^2(\Rd)$ is an admissible source, and $Z^\infty(f)=\|f\|^2/(c\sigt)$.
The criterion on $\Rd$ thus reads
\begin{equation}\label{eq:criterioninf}
  \rr Z^\infty(f)+(1-\rr)X_N^\infty(f)-X^\infty(f)\ge0\qquad\text{for all }f\in L^2(\Rd).
\end{equation}
For $f\in L^2(\Om)$, we denote by $f^0$ its extension by zero to $\Rd$.
Since $\sigs\le c\sigt$, we have $Z(f)\ge\|f\|^2/(c\sigt)=Z^\infty(f^0)$ for $f\in\mathcal A(\sigs)$.
Hence,~\eqref{eq:criterion} for $f$ follows from~\eqref{eq:criterioninf} for $f^0$ once we know that $X(f)=X^\infty(f^0)$ and $X_N(f)\ge X_N^\infty(f^0)$.
Section~\ref{sec:J} proves these relations, and Section~\ref{sec:infinite} determines the values of $\rr$ for which~\eqref{eq:criterioninf} holds.

\subsection{Extension along characteristics}\label{sec:J}

We relate $X$ and $X_N$ to $X^\infty$ and $X_N^\infty$ by extending even functions along characteristics into an absorbing exterior, which replaces the boundary term of $b$ by an exterior energy.
On the exterior $\Omext=\Rd\setminus\overline\Om$, the form $b^{\mathrm{ext}}$ on $\Wp(\Omext)$ is defined as $b^\infty$ with $\Omext$ in place of $\Rd$.
Let $\Gamma_+=\{(r,s)\in\dOm\times\Sph:\ s\cdot\nu(r)>0\}$ be the outgoing part of the boundary, and let $\mathcal N$ be the set of $(x,s)\in\Omext\times\Sph$ whose line $\{x+ts_\parallel:\ t\in\mathbb R\}$ does not meet $\Om$.
For even $\Phi\in L^2(\dOm\times\Sph;|s\cdot\nu|)$, the extension along characteristics is the even function $\Phi^{\mathrm{ext}}$ on $\Omext\times\Sph$ with $\Phi^{\mathrm{ext}}=0$ on $\mathcal N$ and
\begin{equation}\label{eq:J}
  \Phi^{\mathrm{ext}}(r+ts_\parallel,\pm s)=\Phi(r,s)\,e^{-\sigt t}\qquad\text{for }(r,s)\in\Gamma_+,\ t>0 .
\end{equation}
By the convexity of $\Om$, this defines $\Phi^{\mathrm{ext}}$ almost everywhere; see~\cite[Sec.~II.2]{GolseLionsPerthameSentis1988},~\cite{egger2019}.
The following lemma shows that $\Phi^{\mathrm{ext}}$ is the extension of least exterior energy.

\begin{lemma}[minimal-energy exterior extension]\label{lem:J}
Let $w\in L^2(\Omext\times\Sph)$ be even with $s\cdot\nabla w\in L^2(\Omext\times\Sph)$.
Then $w\in\Wp(\Omext)$, i.e., the trace $w|_{\dOm}$ belongs to $L^2(\dOm\times\Sph;|s\cdot\nu|)$, and
\begin{equation}\label{eq:Jiso}
  b^{\mathrm{ext}}(w,w)\ge\big\langle|s\cdot\nu|\,w,\,w\big\rangle_{\dOm},
\end{equation}
with equality if and only if $w=(w|_{\dOm})^{\mathrm{ext}}$ almost everywhere.
Moreover, for every even $\Phi\in L^2(\dOm\times\Sph;|s\cdot\nu|)$, we have $\Phi^{\mathrm{ext}}\in\Wp(\Omext)$, $\Phi^{\mathrm{ext}}|_{\dOm}=\Phi$, and $b^{\mathrm{ext}}(\Phi^{\mathrm{ext}},\Phi^{\mathrm{ext}})=\langle|s\cdot\nu|\,\Phi,\Phi\rangle_{\dOm}$.
\end{lemma}

\begin{proof}
\textit{Step 1: energy along exterior half-lines.}
By convexity, a half-line that leaves $\Om$ does not re-enter it.
Hence, the map $(r,s,t)\mapsto(r+ts_\parallel,s)$ on $\Gamma_+\times(0,\infty)$ is injective, and for almost every $(x,s)\in(\Omext\times\Sph)\setminus\mathcal N$, exactly one of the pairs $(x,s)$ and $(x,-s)$ belongs to its image.
As in~\cite[Lem.~2.1]{ChoulliStefanov1999}, the change of variables $x=r+ts_\parallel$, whose Jacobian is $|s\cdot\nu(r)|$ by the area formula, gives, for $v=\sigt^{-1}|s\cdot\nabla w|^2+\sigt|w|^2$, which is even in $s$,
\begin{equation}\label{eq:Jchange}
  b^{\mathrm{ext}}(w,w)=\int_{\mathcal N}v\,\mathrm d(x,s)+2\int_{\Gamma_+}\int_0^\infty v(r+ts_\parallel,s)\,\mathrm dt\ |s\cdot\nu|\,\mathrm d(r,s),
\end{equation}
where $\mathrm d(r,s)=\mathrm dS(r)\,\mathrm ds/(4\pi)$ and $\mathrm d(x,s)=\mathrm dx\,\mathrm ds/(4\pi)$.
For almost every $(r,s)\in\Gamma_+$, the function $y(t)=w(r+ts_\parallel,s)$ is absolutely continuous with $y'(t)=(s\cdot\nabla w)(r+ts_\parallel,s)$ and $y(0)=w(r,s)$, and~\eqref{eq:Jchange} gives $y\in H^1(0,\infty)$.
In particular, $y(t)\to0$ as $t\to\infty$, since $|y|^2$ and its derivative $2\operatorname{Re}(y'\overline y)$ are integrable.
Integrating $|y'|^2/\sigt+\sigt|y|^2=|y'+\sigt y|^2/\sigt-(|y|^2)'$, we can further write
\[
  \int_0^\infty v(r+ts_\parallel,s)\,\mathrm dt=|w(r,s)|^2+\int_0^\infty\frac{|y'+\sigt y|^2}{\sigt}\,\mathrm dt .
\]
Since $\langle|s\cdot\nu|\,w,w\rangle_{\dOm}=2\int_{\Gamma_+}|s\cdot\nu|\,|w|^2\,\mathrm d(r,s)$ for even $w$, the preceding identity and~\eqref{eq:Jchange} yield
\begin{equation}\label{eq:Jdefect}
  b^{\mathrm{ext}}(w,w)=\big\langle|s\cdot\nu|\,w,w\big\rangle_{\dOm}+\int_{\mathcal N}v\,\mathrm d(x,s)+2\int_{\Gamma_+}\int_0^\infty\frac{|y'+\sigt y|^2}{\sigt}\,\mathrm dt\ |s\cdot\nu|\,\mathrm d(r,s).
\end{equation}

\textit{Step 2: trace inequality and equality.}
All terms in~\eqref{eq:Jdefect} are nonnegative, which proves the trace property and~\eqref{eq:Jiso}.
Equality holds if and only if $w=0$ on $\mathcal N$ and $y'=-\sigt y$ on almost every outgoing half-line, i.e., $w=(w|_{\dOm})^{\mathrm{ext}}$ by~\eqref{eq:J} and since $w$ is even.

\textit{Step 3: the extension $\Phi^{\mathrm{ext}}$.}
For $\Phi$ as in the statement and $w=\Phi^{\mathrm{ext}}$, we have $y'=-\sigt y$, so that $v=2\sigt|y|^2=-(|y|^2)'$ on each outgoing half-line, with $\int_0^\infty v\,\mathrm dt=|\Phi(r,s)|^2$.
Test functions with compact support in $\Omext\times\Sph$ vanish near both ends of each outgoing half-line, so that an integration by parts along the half-lines identifies the derivative of $\Phi^{\mathrm{ext}}$ along characteristics with its weak derivative $s\cdot\nabla\Phi^{\mathrm{ext}}$.
By~\eqref{eq:Jchange}, $\Phi^{\mathrm{ext}}$ and $s\cdot\nabla\Phi^{\mathrm{ext}}$ are square integrable, and the exterior energy of $\Phi^{\mathrm{ext}}$ is $\langle|s\cdot\nu|\,\Phi,\Phi\rangle_{\dOm}$.
Thus $\Phi^{\mathrm{ext}}\in\Wp(\Omext)$ with trace $\Phi$.
\end{proof}

For $v\in\Wp$, we denote by $\tilde v$ its extension along characteristics, i.e., $\tilde v=v$ on $\Om\times\Sph$ and $\tilde v=(v|_{\dOm})^{\mathrm{ext}}$ on $\Omext\times\Sph$.
Since the traces of $v$ and $(v|_{\dOm})^{\mathrm{ext}}$ on $\dOm$ coincide by Lemma~\ref{lem:J}, we have $\tilde v\in\Wp(\Rd)$~\cite[Lem.~2.5]{Agoshkov98}.
Conversely, for $w\in\Wp(\Rd)$, the traces on $\dOm$ from $\Om$ and from $\Omext$ coincide~\cite[Lem.~2.5]{Agoshkov98}, and Lemma~\ref{lem:J} shows that $w|_\Om\in\Wp$.

\begin{lemma}[restriction and extension]\label{lem:E1}
\begin{enumerate}
\item[(a)] For $v\in\Wp$, we have
\[
 b(v,v)=b^\infty(\tilde v,\tilde v)=\min_{\substack{w\in\Wp(\Rd)\\w|_\Om=v}} b^\infty(w,w).
\]
\item[(b)] For $f\in L^2(\Om)$ and every even $N\ge0$, the energy functionals satisfy
\begin{equation}\label{eq:domainforms}
  X(f)=X^\infty(f^0),\qquad X_N(f)\ge X_N^\infty(f^0).
\end{equation}
\end{enumerate}
\end{lemma}

\begin{proof}
For $w\in\Wp(\Rd)$, we have
\[
  b^\infty(w,w)=b\big(w|_\Om,w|_\Om\big)-\langle|s\cdot\nu|\,w,w\rangle_{\dOm}+b^{\mathrm{ext}}\big(w|_{\Omext},w|_{\Omext}\big).
\]
If $w|_\Om=v$, then the trace of $w|_{\Omext}$ is $v|_{\dOm}$, and~\eqref{eq:Jiso} shows that $b^\infty(w,w)\ge b(v,v)$, with equality if and only if $w=\tilde v$.
This proves (a).
For (b), we note that $(f^0,\PP w)=(f,\PP(w|_\Om))$ for $w\in\Wp(\Rd)$, since $f^0$ vanishes outside $\Om$.
By (a), restriction maps $\Wp(\Rd)$ onto $\Wp$, and the minimum of $b^\infty(w,w)$ over $w|_\Om=v$ is $b(v,v)$.
Hence, the suprema defining $X^\infty(f^0)$ and $X(f)$ coincide.
Since restriction acts only on the spatial variable, it maps $\Wp_N(\Rd)$ into $\Wp_N$, and (a) gives $X_N^\infty(f^0)\le X_N(f)$.
The extension along characteristics need not map $\Wp_N$ into $\Wp_N(\Rd)$, so equality may fail.
\end{proof}

\subsection{Fourier analysis in the infinite homogeneous medium}\label{sec:infinite}

As in the classical Fourier analysis of DSA~\cite[Sec.~II.B]{AdamsLarsen02}, the Fourier transform decouples the whole-space problems into one angular problem for each frequency.
For $N=0$, most of the computations below are as there; in addition, we express the energy functionals $X$, $X_N$, and $Z$ on $\Rd$ through Fourier symbols, which is the form in which they enter the criterion of Theorem~\ref{thm:rate}.

\subsubsection{Fourier symbols}\label{sec:symbols}

We use the unitary Fourier transform
\[
  \hat f(\xi)=(2\pi)^{-d/2}\int_{\Rd} f(r)\,e^{-\mathrm i\xi\cdot r}\,\mathrm dr,\qquad\xi\in\Rd,
\]
and the dimensionless frequency $\lambda=|\xi|/\sigt\ge0$.
For $\xi\in\Rd\setminus\{0\}$, the polar axis $\omega\in\Sph$ is obtained from $\xi/|\xi|$ by appending $3-d$ zeros, in accordance with the identification of $\Rd$ with a subspace of $\mathbb R^3$ in Section~\ref{sec:setting}, so that $\mu=s\cdot\omega=s_\parallel\cdot\xi/|\xi|$.
Since the Fourier transform maps $s\cdot\nabla$ to the multiplication by $\mathrm i|\xi|\mu=\mathrm i\sigt\lambda\mu$, applying Plancherel's identity to the two terms of $b^\infty$ gives
\begin{equation}\label{eq:bsymbol}
  b^\infty(v,w)=\sigt\int_{\Rd}\big(\hat v(\xi,\cdot),\hat w(\xi,\cdot)\big)_\lambda\,\mathrm d\xi\qquad\text{for all }v,w\in\Wp(\Rd),
\end{equation}
where $(p,q)_{\lambda}=\PP\big((1+\lambda^2\mu^2)\,p\,\overline q\big)$ is an inner product of functions of $s$ with the norm $\|p\|_{\lambda}=(p,p)_{\lambda}^{1/2}$.
Hence, by~\eqref{eq:bsymbol} and Plancherel's identity for $(f,\PP w)$, a function $v\in\Wp(\Rd)$ solves~\eqref{eq:EL} on $\Wp(\Rd)$ if, for almost every $\xi$, its Fourier transform $\hat v(\xi,\cdot)$ solves the angular problem
\begin{equation}\label{eq:angular}
  \sigt\,\big(\hat v(\xi,\cdot),q\big)_\lambda=\hat f(\xi)\,\overline{\PP q}\qquad\text{for all even }q\text{ with }\|q\|_\lambda<\infty.
\end{equation}
Since the Fourier transform acts only on the spatial variable, $w\in\Wp(\Rd)$ belongs to $\Wp_N(\Rd)$ if and only if $\hat w(\xi,\cdot)\in\mathbb H_N$ for almost every $\xi$, and the same statement holds on $\Wp_N(\Rd)$ with $q\in\mathbb H_N$ in~\eqref{eq:angular}.
We next show that~\eqref{eq:angular} is solved by $\hat v=(\hat f/\sigt)\,g_\lambda$ with
\[
  g_\lambda(\mu)=\frac{1}{1+\lambda^2\mu^2},\qquad\mu=s\cdot\omega .
\]
Indeed, $(1+\lambda^2\mu^2)g_\lambda=1$ gives $(g_\lambda,q)_\lambda=\overline{\PP q}$ for even $q$.
We define
\begin{equation}\label{eq:Xhat}
  \widehat X(\lambda)=\PP(g_\lambda)=\frac{\arctan\lambda}{\lambda}\qquad\text{for }\lambda>0,
\end{equation}
and we set $\widehat X(0)=1$.
Here, we used that
\begin{equation}\label{eq:polar}
  \PP\big(h(s\cdot\omega)\big)=\frac12\int_{-1}^{1}h(\mu)\,\mathrm{d}\mu\qquad\text{for all integrable }h:[-1,1]\to\mathbb{C}.
\end{equation}
In view of the Galerkin orthogonality in Section~\ref{sec:forms}, the solution on $\Wp_N(\Rd)$ is obtained at each frequency from the $(\cdot,\cdot)_\lambda$-orthogonal projection of $g_\lambda$ onto $\mathbb H_N$.
For even $N\ge0$, we thus let $p_*\in\mathbb H_N$ be the best approximation of $g_\lambda$ in $\mathbb H_N$ with respect to $\|\cdot\|_\lambda$, so that $(p_*,q)_\lambda=(g_\lambda,q)_\lambda=\overline{\PP q}$ for all $q\in\mathbb H_N$.
Since the weight $1+\lambda^2\mu^2$ and $g_\lambda$ are real and invariant under rotations about $\omega$, so is $p_*$, by uniqueness.
The functions in $\mathbb H_N$ that are invariant under these rotations, i.e., the zonal functions, are the even polynomials in $\mu$ of degree at most $N$, spanned by the Legendre polynomials $P_0(\mu),P_2(\mu),\ldots,P_N(\mu)$.
Hence, $p_*$ is a real even polynomial in $\mu$ of degree at most $N$ whose coefficients depend only on $\lambda$, and $\PP(p_*)$ is independent of $\omega$.
Similarly, we set $\widehat X_N(\lambda)=\PP(p_*)$.
Consequently, $\widehat X=\|g_\lambda\|_\lambda^2$ and $\widehat X_N=(p_*,g_\lambda)_\lambda=\|p_*\|_\lambda^2$, and Pythagoras' theorem gives
\begin{equation}\label{eq:XminusY}
  \widehat X(\lambda)-\widehat X_N(\lambda)=\|g_\lambda-p_*\|_\lambda^2=\min_{p\in\mathbb H_N}\|g_\lambda-p\|_\lambda^2 .
\end{equation}
Thus $\widehat X(\lambda)-\widehat X_N(\lambda)>0$ for $\lambda>0$, since then $g_\lambda(s\cdot\omega)\notin\mathbb H_N$, and $\widehat X_N$ is nondecreasing in $N$, since the spaces $\mathbb H_N$ are nested.

\begin{lemma}[symbols of the energy functionals]\label{lem:symbols}
Let $N\ge0$ be even.
Then, for all $f\in L^2(\Rd)$,
\[
  X^\infty(f)=\int_{\Rd}\frac{\widehat X(\lambda)}{\sigt}\,|\hat f(\xi)|^2\,\mathrm d\xi,\qquad
  X_N^\infty(f)=\int_{\Rd}\frac{\widehat X_N(\lambda)}{\sigt}\,|\hat f(\xi)|^2\,\mathrm d\xi .
\]
Moreover, the solutions $v\in\Wp(\Rd)$ and $\chi\in\Wp_N(\Rd)$ of~\eqref{eq:EL} with $b^\infty$ in place of $b$, for $W=\Wp(\Rd)$ and $W=\Wp_N(\Rd)$, respectively, are given by $\hat v=(\hat f/\sigt)\,g_\lambda$ and $\hat\chi=(\hat f/\sigt)\,p_*$.
\end{lemma}

\begin{proof}
We consider $W=\Wp_N(\Rd)$; the case $W=\Wp(\Rd)$ follows in the same way with $g_\lambda$ in place of $p_*$.
By the discussion before~\eqref{eq:XminusY}, the function $\chi$ with $\hat\chi=(\hat f/\sigt)\,p_*$ solves~\eqref{eq:EL} on $\Wp_N(\Rd)$, provided that $\chi\in\Wp_N(\Rd)$.
Since the projection onto the finite-dimensional space $\mathbb H_N$ depends continuously on $\lambda$ and $\omega$, the function $\hat\chi$ depends measurably on $\xi$.
Moreover, $\|p_*\|_\lambda^2\le\|g_\lambda\|_\lambda^2=\widehat X(\lambda)\le1$, so that~\eqref{eq:bsymbol} gives $b^\infty(\chi,\chi)\le\|f\|^2/\sigt$.
Hence, $\chi\in\Wp_N(\Rd)$, and~\eqref{eq:XWformula} on $\Rd$ gives $X_N^\infty(f)=(f,\PP\chi)=\int_{\Rd}|\hat f|^2\,\widehat X_N(\lambda)\,\mathrm d\xi/\sigt$.
\end{proof}

For $\rr\in[0,1]$, let
\begin{equation}\label{eq:deltaN}
  \delta_N(\lambda)=\frac{\rr}{c}+(1-\rr)\,\widehat X_N(\lambda)-\widehat X(\lambda),\qquad\lambda\ge0 .
\end{equation}
By Lemma~\ref{lem:symbols} and Plancherel's identity for $Z^\infty$, the left-hand side of~\eqref{eq:criterioninf} is
\begin{equation}\label{eq:critidentity}
  \rr Z^\infty(f)+(1-\rr)X_N^\infty(f)-X^\infty(f)=\frac1{\sigt}\int_{\Rd}\delta_N\Big(\frac{|\xi|}{\sigt}\Big)\,|\hat f(\xi)|^2\,\mathrm d\xi\qquad\text{for all }f\in L^2(\Rd).
\end{equation}
Hence,~\eqref{eq:criterioninf} holds if $\delta_N(\lambda)\ge0$ for all $\lambda>0$, and it remains to determine the values of $\rr$ for which this is the case.

\subsubsection{The infinite-medium rate}\label{sec:wsrate}

Multiplying out shows that the function $\delta_N$ of~\eqref{eq:deltaN} factorizes as
\begin{equation}\label{eq:deltafactor}
  \delta_N(\lambda)=\frac1c\big(1-c\,\widehat X_N(\lambda)\big)\big(\rr-\widehat{\mathcal G}_N(\lambda)\big),\qquad\lambda>0,
\end{equation}
where
\begin{equation}\label{eq:Gsymbol}
  \widehat{\mathcal G}_N(\lambda)=\frac{c\,\big(\widehat X(\lambda)-\widehat X_N(\lambda)\big)}{1-c\,\widehat X_N(\lambda)},\qquad\lambda>0 .
\end{equation}
Since $0\le\widehat X_N(\lambda)<\widehat X(\lambda)<1$ by~\eqref{eq:XminusY} and $\arctan\lambda<\lambda$, the denominator in~\eqref{eq:Gsymbol} is positive.
Moreover, $\delta_N(\lambda)\ge0$ for all $\lambda>0$ if and only if $\rr\ge\widehat{\mathcal G}_N(\lambda)$ for all $\lambda>0$, i.e., if and only if
\begin{equation}\label{eq:rhoinf}
  \rr\ge\rho_{\infty,N}(c)\qquad\text{with}\qquad\rho_{\infty,N}(c)=\sup_{\lambda>0}\widehat{\mathcal G}_N(\lambda).
\end{equation}
We write $\rinf(c)=\rho_{\infty,0}(c)$.
\begin{remark}[iteration in the infinite medium]\label{rem:Ginf}
The function $\widehat{\mathcal G}_N$ is the symbol of the error propagation operator of the iteration on $\Rd$ with the scattering cross section $c\sigt$ and the correction space $\Wp_N(\Rd)$~\cite{AdamsLarsen02}.
Hence, $\rho_{\infty,N}(c)$ is the rate obtained by Fourier analysis; see~\cite[Sec.~II.B]{AdamsLarsen02} for $N=0$.
Indeed, by Lemma~\ref{lem:symbols}, the source iteration operator $\mathcal S^\infty\eta=\PP v$ on $\Rd$, with the solution $v$ of~\eqref{eq:EL} on $\Wp(\Rd)$ for $f=c\sigt\eta$, is the Fourier multiplier with the symbol $c\widehat X$.
As in Section~\ref{sec:dsa}, the correction $\chi\in\Wp_N(\Rd)$ for an error $\varepsilon\in L^2(\Rd)$ solves~\eqref{eq:EL} on $\Wp_N(\Rd)$ with $b^\infty$ and the source $c\sigt\big((\mathcal I-\mathcal S^\infty)\varepsilon+\PP\chi\big)$.
Lemma~\ref{lem:symbols} thus gives $\hat\chi=c\big((1-c\widehat X)\hat\varepsilon+\PP\hat\chi\big)p_*$, and applying $\PP$ and solving for $\PP\hat\chi$ yields
\[
 \hat\chi=c\,\frac{1-c\widehat X}{1-c\widehat X_N}\,\hat\varepsilon\,p_*,\qquad c\widehat X\hat\varepsilon-\PP\hat\chi=\widehat{\mathcal G}_N\,\hat\varepsilon .
\]
Since
\[
0\le\frac{1-c\widehat X}{1-c\widehat X_N}\le1
\]
and $\|p_*\|_\lambda\le1$, the formula defines a correction satisfying $b^\infty(\chi,\chi)\le c^2\sigma_t\|\varepsilon\|^2$, also for $c=1$.
\end{remark}

We collect the properties of $\widehat{\mathcal G}_N$ that are used below.

\begin{proposition}[properties of the symbol]\label{prop:symbol}
Let $c\in(0,1]$, and let $N\ge0$ be even.
Then $\widehat X_N$ and $\widehat{\mathcal G}_N$ are real analytic on $(0,\infty)$, and $\widehat{\mathcal G}_N$ is positive there and tends to zero as $\lambda\to0$ and as $\lambda\to\infty$.
In particular, the supremum in~\eqref{eq:rhoinf} is attained at some $\lambda_*>0$, and $0<\rho_{\infty,N}(c)<c$.
\end{proposition}

\begin{proof}
We fix the polar axis $\omega$ and a basis $(Y_j)$ of $\mathbb H_N$.
The coefficients of $p_*$ in this basis solve a linear system with the Gram matrix $\big((Y_k,Y_j)_\lambda\big)_{j,k}$ and the right-hand side $\big((g_\lambda,Y_j)_\lambda\big)_j=\big(\PP(\overline{Y_j})\big)_j$, which does not depend on $\lambda$.
The entries $\PP\big((1+\lambda^2\mu^2)\,Y_k\overline{Y_j}\big)$ of the Gram matrix are polynomials in $\lambda$, and the matrix is positive definite for every real $\lambda$.
By Cramer's rule, $\widehat X_N=\PP(p_*)$ is thus a rational function of $\lambda$ without real poles; in particular, it is real analytic.
The function $\widehat X(\lambda)=\arctan(\lambda)/\lambda$ is real analytic on $(0,\infty)$ as well.
Since the numerator and the denominator in~\eqref{eq:Gsymbol} are positive on $(0,\infty)$, the quotient $\widehat{\mathcal G}_N$ is real analytic and positive there.

For $N=0$, the space $\mathbb H_0$ consists of the constants, so that $p_*=(g_\lambda,1)_\lambda/(1,1)_\lambda=1/(1+\lambda^2/3)$ and $\widehat X_0(\lambda)=1/(1+\lambda^2/3)$.
As $\lambda\to0$, the numerator in~\eqref{eq:Gsymbol} is thus at most $c(\widehat X-\widehat X_0)=\mathcal O(\lambda^4)$ by~\eqref{eq:XminusY}, and the denominator is at least $1-\widehat X=\lambda^2/3+\mathcal O(\lambda^4)$.
Hence, $\widehat{\mathcal G}_N(\lambda)\to0$.
Since $\widehat X_N\ge0$ and $c\widehat X\le1$, we have $c\,(\widehat X-\widehat X_N)\le c\widehat X\,(1-c\widehat X_N)$, i.e.,
\[
  \widehat{\mathcal G}_N(\lambda)\le c\,\widehat X(\lambda)\le\frac{c\pi}{2\lambda}\qquad\text{for all }\lambda>0,
\]
so that $\widehat{\mathcal G}_N(\lambda)\to0$ as $\lambda\to\infty$.
Hence, the continuous and positive function $\widehat{\mathcal G}_N$ attains its supremum at some $\lambda_*>0$, and $0<\rho_{\infty,N}(c)=\widehat{\mathcal G}_N(\lambda_*)\le c\,\widehat X(\lambda_*)<c$.
\end{proof}

Note that, for $N=0$, the quotient $\widehat{\mathcal G}_0/c=(\widehat X-\widehat X_0)/(1-c\widehat X_0)$ with $\widehat X_0(\lambda)=1/(1+\lambda^2/3)$ is nondecreasing in $c$.
Taking the supremum over $\lambda>0$, we thus obtain, cf.~\cite[Sec.~II.B]{AdamsLarsen02},~\cite[Table~I]{MillerLarsen1986},
\begin{equation}\label{eq:rhoc}
  \rinf(c)\le c\,\rinf(1),\qquad \rinf(1)=\max_{\lambda>0}\frac{(\lambda^2+3)\arctan\lambda-3\lambda}{\lambda^3}\approx0.2246657.
\end{equation}

\begin{remark}[the value $0.2247$]\label{rem:value}
Let $g(x)=\big((x^2+3)\arctan x-3x\big)/x^3$ be the function in~\eqref{eq:rhoc}, and let $h(x)=\arctan x-x(7x^2+9)/\big((1+x^2)(9+x^2)\big)$.
A direct computation gives
\[
  g'(x)=-\frac{x^2+9}{x^4}\,h(x),\qquad h'(x)=\frac{8x^4(x^2-3)}{(1+x^2)^2(9+x^2)^2}.
\]
Hence, $h$ is decreasing on $(0,\sqrt3)$ and increasing on $(\sqrt3,\infty)$.
Since $h(0)=0$ and $h(x)\to\pi/2$ as $x\to\infty$, the function $h$ is negative on $(0,x_0)$ and positive on $(x_0,\infty)$ for some $x_0>\sqrt3$, so that $g$ attains its maximum at $x_0$.
Inserting $h(x_0)=0$ gives $g(x_0)=4x_0^2/\big((1+x_0^2)(9+x_0^2)\big)$, and the right-hand side is decreasing in $x_0>\sqrt3$.
Since $h(2.529)<0$, we have $x_0>2.529$, and hence $\rinf(1)=g(x_0)<0.224682<0.2247$.
\end{remark}

\subsection{Convergence on bounded convex domains}\label{sec:rate}

Lemma~\ref{lem:decomp} below combines Sections~\ref{sec:J} and~\ref{sec:infinite} to prove~\eqref{eq:criterion} for $\rr=\rho_{\infty,N}(c)$; it concerns only the functionals and does not require coercivity.
Theorem~\ref{thm:rate} turns the criterion into a bound for $\rho(\mathcal G_N)$ if $\alpha_N>0$, which holds for $c<1$ since $\alpha_N\ge\alpha\ge1-c$.
For $c=1$, we first deduce $\alpha>0$ from the lemma with $N=0$ and then apply the lemma for general $N$.

\begin{lemma}[decomposition of the criterion]\label{lem:decomp}
Let $0\le\sigs\le c\sigt$ with $c\in(0,1]$, let $N\ge0$ be even, let $\rr\in[0,1]$, and let $\delta_N$ be defined by~\eqref{eq:deltaN}.
Then, for all $f\in\mathcal A(\sigs)$,
\begin{equation}\label{eq:decomp}
\begin{split}
  \rr\,Z(f)+(1-\rr)\,X_N(f)-X(f)
  ={}&\frac1{\sigt}\int_{\Rd}\delta_N\Big(\frac{|\xi|}{\sigt}\Big)\,\big|\widehat{f^0}(\xi)\big|^2\,\mathrm d\xi
  +(1-\rr)\,\big(X_N(f)-X_N^\infty(f^0)\big)\\
  &+\rr\Big(Z(f)-\frac{\|f\|^2}{c\sigt}\Big),
\end{split}
\end{equation}
where the last two terms are nonnegative.
In particular,~\eqref{eq:criterion} holds for $\rr=\rho_{\infty,N}(c)$.
\end{lemma}

\begin{proof}
By Lemma~\ref{lem:E1}\,(b), we have $X(f)=X^\infty(f^0)$ and $X_N(f)\ge X_N^\infty(f^0)$.
Moreover, $Z^\infty(f^0)=\|f\|^2/(c\sigt)$, and $Z(f)\ge\|f\|^2/(c\sigt)$ since $\sigs\le c\sigt$.
Inserting these relations and~\eqref{eq:critidentity} for $f^0$ gives~\eqref{eq:decomp}, and~\eqref{eq:rhoinf} gives the last statement.
\end{proof}

We refer to the three terms on the right-hand side of~\eqref{eq:decomp} as the Fourier, boundary, and scattering contributions.
The scattering contribution vanishes for $\sigs=c\sigt$.

For $c=1$, we bound $\alpha_0$ by means of the diffusion form of $b$ on $\Wo$.
For $\chi\in\Wo$, $\partial_i\chi=3\PP(s_i\,s\cdot\nabla\chi)$ by~\eqref{eq:moments}, and hence $\|s\cdot\nabla\chi\|^2=\frac13\|\nabla\chi\|^2$.
Thus $\Wo$ is identified with $H^1(\Om)$, and
\begin{equation}\label{eq:b1}
  b(\chi,w)=\Big(\tfrac{1}{3\sigt}\nabla\chi,\nabla w\Big)+\tfrac12\langle\chi,w\rangle_{\dOm}+(\sigt\chi,w)\qquad\text{for all }\chi,w\in\Wo .
\end{equation}
In particular, the correction of classical DSA is a diffusion problem with diffusion coefficient $1/(3\sigt)$, reaction coefficient $\sigt-\sigs$, and the Marshak boundary condition $\frac1{3\sigt}\partial_\nu\chi+\frac12\chi=0$.
Let
\begin{equation}\label{eq:kappa}
  \kappa=\inf_{0\ne\chi\in\Wo}\frac{\big(\tfrac1{3\sigt}\nabla\chi,\nabla\chi\big)+\tfrac12\langle\chi,\chi\rangle_{\dOm}}{(\sigt\chi,\chi)} ,
\end{equation}
which is the smallest eigenvalue of the diffusion operator for pure scattering relative to the weight $\sigt$ and is positive by a Friedrichs inequality.
By~\eqref{eq:b1} and~\eqref{eq:kappa}, $(\sigt\chi,\chi)\le b(\chi,\chi)/(1+\kappa)$, and hence, since $\sigs\le\sigt$,
\begin{equation}\label{eq:coerc1}
  a(\chi,\chi)=b(\chi,\chi)-(\sigs\chi,\chi)\ge b(\chi,\chi)-(\sigt\chi,\chi)\ge\frac{\kappa}{1+\kappa}\,b(\chi,\chi)\qquad\text{for all }\chi\in\Wo,
\end{equation}
i.e., $\alpha_0\ge\kappa/(1+\kappa)$, with equality for $\sigs=\sigt$.
Since $\alpha\le\alpha_N\le\alpha_0$, it remains to bound $\alpha$ from below.
Corollary~\ref{cor:coercivity} with $W_\star=\Wo$ does this, with its hypothesis supplied by Lemma~\ref{lem:decomp} for $N=0$, and neither result uses the iteration or Theorem~\ref{thm:rate}.

\begin{corollary}[coercivity for $c=1$]\label{cor:c1}
Let (A1)--(A4) hold, and let $0\le\sigs\le\sigt$.
Then $\alpha\ge\underline\alpha$ with $\underline\alpha=\big(1-\rinf(1)\big)\,\kappa/(1+\kappa)$; i.e., $a(v,v)\ge\underline\alpha\,b(v,v)$ for all $v\in\Wp$.
In particular, $\alpha_W\ge\underline\alpha$ for every closed subspace $W\subset\Wp$, and the iteration with the correction space $\Wp_N$ is well defined, i.e., $\alpha_N>0$, for every even $N\ge0$.
If $\sigs=\sigt$, then moreover $\alpha\le\alpha_0=\kappa/(1+\kappa)$.
\end{corollary}

\begin{proof}
Since $k$ is nondecreasing in $\sigs$, $\alpha$ is nonincreasing in $\sigs$, and it suffices to consider $\sigs=\sigt$.
By Lemma~\ref{lem:decomp} with $N=0$ and $c=1$,~\eqref{eq:criterion} holds with $W_\star=\Wo$ and $\rr=\rinf(1)$.
Corollary~\ref{cor:coercivity} and~\eqref{eq:coerc1} yield $\alpha\ge(1-\rinf(1))\,\alpha_0\ge\underline\alpha$, and $\alpha_W\ge\alpha$ gives the second statement.
For $\sigs=\sigt$, equality holds in~\eqref{eq:coerc1} for a minimizer in~\eqref{eq:kappa}, so that $\alpha\le\alpha_0=\kappa/(1+\kappa)$.
\end{proof}

\begin{theorem}[bound by the infinite-medium rate]\label{thm:main}
Let (A1)--(A4) hold with $c\in(0,1]$, and let $N\ge0$ be even.
Then
\[
  \rho(\mathcal G_N)\le\rho_{\infty,N}(c).
\]
In particular, $\rho(\mathcal G_0)\le\rinf(c)\le0.2247\,c$.
\end{theorem}

\begin{proof}
By Corollary~\ref{cor:c1}, $\alpha_N>0$.
Lemma~\ref{lem:decomp} and Theorem~\ref{thm:rate} give the bound.
The last statement follows from~\eqref{eq:rhoc} and Remark~\ref{rem:value}.
\end{proof}

\begin{remark}[dependence on the optical thickness]\label{rem:sigt}
Multiplying numerator and denominator in~\eqref{eq:kappa} by $3\sigt$ shows that $\kappa=\Lambda_{\mathrm R}(3\sigt/2)/(3\sigt^2)$, where $\Lambda_{\mathrm R}(\gamma)$ denotes the smallest eigenvalue of $-\Delta$ on $\Om$ with the Robin condition $\partial_\nu\chi+\gamma\chi=0$.
Since $\Lambda_{\mathrm R}(\gamma)$ is nondecreasing in $\gamma$ and bounded by the smallest Dirichlet eigenvalue $\Lambda_{\mathrm D}$, we have $0<\Lambda_{\mathrm R}(3\sigma_-/2)\le\Lambda_{\mathrm R}(3\sigt/2)\le\Lambda_{\mathrm D}$ for $\sigt\ge\sigma_->0$; hence, $\kappa$ and $\underline\alpha$ are of order $\sigt^{-2}$ on a fixed domain as $\sigt\to\infty$.
For $\sigs=\sigt$, this order is optimal by Corollary~\ref{cor:c1}.
Positivity of $\alpha$ for $c=1$ is known in many settings.
For instance, for constant cross sections and $d\in\{2,3\}$, the bound $\|\mathcal S\|_{\sigs}\le c\,(1-e^{-\sigt\operatorname{diam}\Om})$~\cite[Thm.~2.23]{Blake16} and $\|\mathcal S\|_{\sigs}=1-\alpha$ give $\alpha\ge e^{-\sigt\operatorname{diam}\Om}$ for $c=1$; see also~\cite[Thm.~8.7]{EggerSchlottbom2014Lp} for a related bound of the spectral radius of the source iteration, and~\cite{EggerSchlottbom14} for well-posedness with vanishing absorption.
Such bounds are exponentially small if $\sigt\operatorname{diam}\Om$ is large, whereas Corollary~\ref{cor:c1} gives the optimal order $\sigt^{-2}$.
\end{remark}

\section{Convergence for variable total cross section}\label{sec:contrast}

For slabs, the bound $\rinf(c)$ holds also for variable total cross section~\cite[Thm.~4.10]{SchlottbomSlab}, so that Theorem~\ref{thm:contrast} below is weaker there.
In several space dimensions, however, computed spectral radii of discretized iterations for heterogeneous media have been reported to exceed $\rinf(c)$.
With the bounds $\sigma_-\le\sigt\le\sigma_+$ of (A2), we call $K=\sigma_+/\sigma_-\ge1$ the contrast of $\sigt$.
For the lattice problem of~\cite[Sec.~7 and Fig.~1]{DPS2022} with $c\approx0.999$ and $K\approx10$, the reported spectral radius for $N=0$ is about $0.29$~\cite[Table~2]{DPS2022}, compared with $\rinf(c)\approx0.224$, and for large contrasts, spectral radii close to $c$ have been reported~\cite[Table~I]{Warsa_2004}.
Although these are discrete computations, they suggest that $\rinf(c)$ is not a bound for variable total cross section in several space dimensions.
The Fourier analysis of Section~\ref{sec:infinite} no longer applies, and we instead compare the energy $E$ of~\eqref{eq:ME} and the reduced energy $E_\star$ of Section~\ref{sec:criterion} with those of a homogeneous medium on the same domain.
For constant scattering ratio and a suitable homogeneous medium, the energies differ at most by the factors $K^{\pm1/2}$.
The bound for the homogeneous medium gives a bound for $\sigt$ by statement (iv) of Theorem~\ref{thm:rate}, an inequality between two values of the reduced energy.
This bound involves
\[
 \beta=\frac{K-1}{K+1},\qquad
 F_K(\rr)=\Big(\frac{\sqrt\rr+\beta}{1+\beta\sqrt\rr}\Big)^2\quad\text{for }\rr\in[0,1].
\]
Since $\sqrt\rr+\beta<1+\beta\sqrt\rr$ for $\rr\in[0,1)$, we have $F_K(\rr)<1$ for $\rr<1$.

\begin{theorem}[bound in terms of the contrast]\label{thm:contrast}
Let (A1)--(A3) hold with $c\in(0,1]$, and let $N\ge0$ be even.
Then $\alpha>0$; i.e., $a$ is coercive on $\Wp$.
Moreover, the iteration with the correction space $\Wp_N$ is well defined, i.e., $\alpha_N>0$, and
\begin{equation}\label{eq:contrast}
 \rho(\mathcal G_N)\le\min\big\{F_K(\rho_{\infty,N}(c)),\,c\,F_K(\rho_{\infty,N}(1))\big\}<c .
\end{equation}
\end{theorem}

\begin{proof}
\textit{Step 1: reduction to $\sigs=c\sigt$.}
Since $k$ is nondecreasing in $\sigs$, the constant $\alpha$ is nonincreasing in $\sigs$, so that $\alpha$ is bounded from below by its value for $\sigs=\sigt$.
If the iterations for the scattering cross sections $c\sigt$ and $\sigt$ with the correction space $\Wp_N$ are well defined, Corollary~\ref{cor:mono} with $t=1$ and $t=c$, respectively, bounds $\rho(\mathcal G_N)$ by the rate for $c\sigt$ and by $c$ times the rate for $\sigt$.
It thus suffices to show, for every $c\in(0,1]$ and $\sigs=c\sigt$, that $\alpha>0$ and $\rho(\mathcal G_N)\le F_K(\rho_{\infty,N}(c))$.
The last inequality in~\eqref{eq:contrast} follows from $\rho_{\infty,N}(1)<1$, see Proposition~\ref{prop:symbol}, and $F_K(\rr)<1$ for $\rr<1$.

\textit{Step 2: comparison of energies and coercivity.}
Let $\sigs=c\sigt$ with $c\in(0,1]$, so that $L^2(\Om;\sigs\,\mathrm dr)=L^2(\Om)$.
We mark by the superscript $\circ$ the quantities for the reference problem with the constant cross sections $\sigt^\circ=\sqrt{\sigma_-\sigma_+}$ and $\sigs^\circ=c\sigt^\circ$ on $\Om$, for which (A1)--(A4) hold.
Let $\eta\in L^2(\Om)$, $v\in\Wp$, and $f=c\sigt\eta$.
Since $\eta$ does not depend on $s$, we have $Z(f)=c\,(\sigt\eta,\eta)$ and $(f,\PP v)=c\,(\sigt\eta,v)$, so that~\eqref{eq:ME} and~\eqref{eq:b} give
\[
 E(\eta,v)=\Big\|\frac{1}{\sqrt{\sigt}}\,s\cdot\nabla v\Big\|^2+\big\langle |s\cdot\nu|\,v,v\big\rangle_{\dOm}+c\,\big\|\sqrt{\sigt}\,(v-\eta)\big\|^2+(1-c)\,\big\|\sqrt{\sigt}\,v\big\|^2,
\]
and $E^\circ(\eta,v)$ is the same expression with $\sigt^\circ$ in place of $\sigt$.
All four terms are nonnegative, and $K^{-1/2}\sigt^\circ=\sigma_-\le\sigt\le\sigma_+=K^{1/2}\sigt^\circ$, so that the weights $1/\sigt$, $1$, and $\sigt$ differ from those of $E^\circ$ at most by the factors $K^{\pm1/2}$.
Therefore,
\begin{equation}\label{eq:Ecomp}
  K^{-1/2}E^\circ(\eta,v)\le E(\eta,v)\le K^{1/2}E^\circ(\eta,v)\qquad\text{for all }\eta\in L^2(\Om),\ v\in\Wp.
\end{equation}
By~\eqref{eq:ME}, $a(v,v)$ is the minimum of $E(\eta,v)$ over $\eta$, so that~\eqref{eq:Ecomp} gives $a(v,v)\ge K^{-1/2}a^\circ(v,v)$, and the same comparison of weights in~\eqref{eq:b} gives $b(v,v)\le K^{1/2}b^\circ(v,v)$.
With Corollary~\ref{cor:c1} for the reference problem, we obtain
\[
  a(v,v)\ge K^{-1/2}a^\circ(v,v)\ge K^{-1/2}\underline\alpha^\circ\,b^\circ(v,v)\ge K^{-1}\underline\alpha^\circ\,b(v,v)\qquad\text{for all }v\in\Wp,
\]
i.e., $\alpha\ge\underline\alpha^\circ/K>0$.

\textit{Step 3: bound for the rate.}
By definition, the reduced energies $E_N(\eta,v)$ and $E_N^\circ(\eta,v)$ are the minima of $E(\eta,v-\chi)$ and $E^\circ(\eta,v-\chi)$ over $\chi\in\Wp_N$, and $\Wp_N$ does not depend on the cross sections.
Hence,~\eqref{eq:Ecomp} gives $K^{-1/2}E_N^\circ\le E_N\le K^{1/2}E_N^\circ$.
Let $\tau_0=\rho_{\infty,N}(c)^{1/2}$ and $\tau=F_K(\rho_{\infty,N}(c))^{1/2}=(\tau_0+\beta)/(1+\beta\tau_0)$.
Since $1\mp\tau=(1\mp\beta)(1\mp\tau_0)/(1+\beta\tau_0)$ and $(1-\beta)/(1+\beta)=1/K$, we have
\begin{equation}\label{eq:FK}
  \frac{1-\tau}{1+\tau}=\frac1K\,\frac{1-\tau_0}{1+\tau_0}.
\end{equation}
Since $\alpha_N^\circ>0$ by Corollary~\ref{cor:c1} and $\rho(\mathcal G_N^\circ)\le\tau_0^2$ by Theorem~\ref{thm:main}, statement (iv) of Theorem~\ref{thm:rate} holds for the reference problem with $\rr=\tau_0^2$.
With~\eqref{eq:FK}, we obtain, for all $\eta\in L^2(\Om)$ and $v\in\Wp$,
\[
 E_N(\eta,-v)\ge K^{-1/2}E_N^\circ(\eta,-v)
 \ge K^{-1/2}\,\frac{1-\tau_0}{1+\tau_0}\,E_N^\circ(\eta,v)
 \ge\frac1K\,\frac{1-\tau_0}{1+\tau_0}\,E_N(\eta,v)
 =\frac{1-\tau}{1+\tau}\,E_N(\eta,v).
\]
Since $\alpha_N\ge\alpha>0$ by Step~2, this is statement (iv) of Theorem~\ref{thm:rate} with $\rr=\tau^2$, which gives $\rho(\mathcal G_N)\le\tau^2=F_K(\rho_{\infty,N}(c))$.
\end{proof}

\begin{remark}[generalized Wielandt inequality]\label{rem:wielandt}
The last estimate of the proof is an instance of the generalized Wielandt inequality~\cite{BauerHouseholder1960}, which bounds the angle $\varphi_2$ between two vectors with respect to a second inner product in terms of their angle $\varphi_1$ with respect to the first.
In the form of~\cite[Cor.~2.3]{LinSinnamon2012}, see also~\cite[Prop.~1.1]{KikiantySinnamon2017}, it applies to the inner products induced by $E_N^\circ$ and $E_N$ on $L^2(\Om)\times(\Wp/\Wp_N)$ and to the subspaces of scalar fluxes $(\eta,0)$ and of angular fluxes $(0,v+\Wp_N)$.
By Remark~\ref{rem:twolevel}, the cosines of the angles between these subspaces are $\rho(\mathcal G_N^\circ)^{1/2}$ and $\rho(\mathcal G_N)^{1/2}$, and the inequality gives $\rho(\mathcal G_N)^{1/2}\le\big(\rho(\mathcal G_N^\circ)^{1/2}+\beta\big)/\big(1+\beta\rho(\mathcal G_N^\circ)^{1/2}\big)$.
Since $\rho(\mathcal G_N^\circ)^{1/2}\le\tau_0$ by Theorem~\ref{thm:main}, this implies $\rho(\mathcal G_N)^{1/2}\le\tau$.
Identity~\eqref{eq:FK} is the case of equality $\tan(\varphi_2/2)=K^{-1/2}\tan(\varphi_1/2)$ of this inequality, taken at the upper bounds $\cos\varphi_1=\tau_0$ and $\cos\varphi_2=\tau$ instead of the actual cosines.
\end{remark}

\begin{remark}[size of the bound]\label{rem:contrastK}
For $K=1$, we have $F_1(\rr)=\rr$, and the first term of the minimum in~\eqref{eq:contrast} is the bound $\rho_{\infty,N}(c)$ of Theorem~\ref{thm:main}.
For $K\to\infty$, we have $\beta\to1$ and $F_K(\rr)\to1$ for every $\rr\in[0,1]$, so that the minimum tends to $c$, the bound of Theorem~\ref{thm:rate}.
The second term is the smaller one if $c<\beta^2$, since $F_K\ge F_K(0)=\beta^2$.
For instance, for $N=0$ and $c=1$, the bound is approximately $0.49$, $0.87$, and $0.99$ for $K=2$, $10$, and $100$.
\end{remark}

\section{Strict inequality and optimality of the bound}\label{sec:sharp}

Throughout this section, let (A1)--(A4) hold with $c\in(0,1]$, and let $N\ge0$ be even.
Moreover, we fix $\rr=\rho_{\infty,N}(c)$ in the whole section, so that $\delta_N$ denotes the function~\eqref{eq:deltaN} for this $\rr$.
Since $\alpha_N>0$ by Corollary~\ref{cor:c1},~\eqref{eq:quotient} gives
\begin{equation}\label{eq:gapquotient}
  \rr-\rho(\mathcal G_N)=\inf_{0\ne f\in\mathcal A(\sigs)}\frac{\mathcal D_N(f)}{Z(f)-X_N(f)},\qquad \mathcal D_N(f)=\rr Z(f)+(1-\rr)X_N(f)-X(f).
\end{equation}
By Lemma~\ref{lem:decomp}, $\mathcal D_N(f)$ is the sum of the Fourier, boundary, and scattering contributions in~\eqref{eq:decomp}, each of which is nonnegative.
For the strict inequality, we bound the Fourier contribution from below by a multiple of $\|f\|^2$.

\begin{theorem}[strict inequality]\label{thm:strict}
Let (A1)--(A4) hold with $c\in(0,1]$, and let $N\ge0$ be even.
Then there exists a constant $\varkappa>0$ depending only on $N$, $c$, $d$, and the optical volume $\sigt^d|\Om|$ such that
\[
  \rho_{\infty,N}(c)-\rho(\mathcal G_N)\ge\varkappa .
\]
\end{theorem}

\begin{proof}
\textit{Step 1: choice of $\varkappa$.}
For $\varkappa>0$, we consider the sublevel set $\Sigma_\varkappa=\{\xi\in\Rd:\ \delta_N(|\xi|)<2\varkappa/c\}$, which depends only on $N$, $c$, $d$, and $\varkappa$.
Since $\widehat X_N\ge0$, we have $\delta_N\ge\rr/c-\widehat X$, and $\widehat X(\lambda)\to0$ as $\lambda\to\infty$.
Hence, $\Sigma_\varkappa$ is bounded for $\varkappa<\rr/2$, and $\delta_N$ does not vanish identically.
By~\eqref{eq:deltaN} and Proposition~\ref{prop:symbol}, $\delta_N$ is real analytic on $(0,\infty)$, so that its zeros in $(0,\infty)$ are isolated.
Since $\delta_N\ge0$ on $(0,\infty)$ by~\eqref{eq:rhoinf}, the intersection of the sets $\Sigma_\varkappa$, $\varkappa>0$, is contained in the union of $\{0\}$ and at most countably many spheres and is thus a null set.
Therefore, $|\Sigma_\varkappa|\to0$ as $\varkappa\downarrow0$, and we fix $\varkappa\in(0,\rr/2)$ such that
\begin{equation}\label{eq:kappachoice}
  (2\pi)^{-d}\,\sigt^d|\Om|\,|\Sigma_\varkappa|\le\frac12 .
\end{equation}
This choice depends only on $N$, $c$, $d$, and $\sigt^d|\Om|$.

\textit{Step 2: the Fourier contribution.}
The dilated set $\sigt\Sigma_\varkappa=\{\xi\in\Rd:\ \delta_N(|\xi|/\sigt)<2\varkappa/c\}$ has the measure $\sigt^d|\Sigma_\varkappa|$.
Let $f\in\mathcal A(\sigs)$.
The Cauchy--Schwarz inequality gives $|\widehat{f^0}(\xi)|^2\le(2\pi)^{-d}|\Om|\,\|f\|^2$ for all $\xi\in\Rd$.
Together with~\eqref{eq:kappachoice} and Plancherel's identity $\|\widehat{f^0}\|=\|f\|$, we obtain
\[
  \int_{\sigt\Sigma_\varkappa}|\widehat{f^0}(\xi)|^2\,\mathrm d\xi\le(2\pi)^{-d}\,|\Om|\,\sigt^d|\Sigma_\varkappa|\,\|f\|^2\le\frac12\|f\|^2,
  \qquad
  \int_{\Rd\setminus\sigt\Sigma_\varkappa}|\widehat{f^0}(\xi)|^2\,\mathrm d\xi\ge\frac12\|f\|^2 .
\]
Since $\delta_N\ge0$ on $(0,\infty)$ and $\delta_N(|\xi|/\sigt)\ge2\varkappa/c$ outside $\sigt\Sigma_\varkappa$, the Fourier contribution satisfies
\[
  \frac1{\sigt}\int_{\Rd}\delta_N\Big(\frac{|\xi|}{\sigt}\Big)\,|\widehat{f^0}(\xi)|^2\,\mathrm d\xi
  \ge\frac{2\varkappa}{c\sigt}\int_{\Rd\setminus\sigt\Sigma_\varkappa}|\widehat{f^0}(\xi)|^2\,\mathrm d\xi
  \ge\varkappa\,\frac{\|f\|^2}{c\sigt}.
\]

\textit{Step 3: conclusion.}
Since $\varkappa\le\rr$, the scattering contribution in~\eqref{eq:decomp} is at least $\varkappa\,\big(Z(f)-\|f\|^2/(c\sigt)\big)$, and the boundary contribution is nonnegative.
Hence, $\mathcal D_N(f)\ge\varkappa\,Z(f)\ge\varkappa\,\big(Z(f)-X_N(f)\big)$, and~\eqref{eq:gapquotient} gives the assertion.
\end{proof}

The constant $\varkappa$ of Theorem~\ref{thm:strict} depends on the optical volume of the domain.
The next theorem shows that, for $\sigs=c\sigt$, the difference $\rr-\rho(\mathcal G_N)$ has no positive lower bound that is independent of the domain.
For a bounded convex domain $\Om$, let $\operatorname{inrad}(\Om)$ denote the radius of the largest ball contained in $\Om$.
The optical inradius $T=\sigt\operatorname{inrad}(\Om)$ is dimensionless.
It is the inradius in units of the mean free path $1/\sigt$.

\begin{theorem}[optimality]\label{thm:sharp}
Let (A1) and (A4) hold, let $\sigs=c\sigt$ with $c\in(0,1]$, and let $N\ge0$ be even.
Then there exists a constant $C>0$ depending only on $N$, $c$, and $d$ such that
\[
  0<\rho_{\infty,N}(c)-\rho(\mathcal G_N)\le\frac{C}{T^2}.
\]
\end{theorem}

For $\sigs=c\sigt$, the scattering contribution in~\eqref{eq:decomp} vanishes, and we choose a source in~\eqref{eq:gapquotient} for which the Fourier and boundary contributions are small.
The following lemma bounds the boundary contribution $(1-\rr)\big(X_N(f)-X_N^\infty(f^0)\big)$ for sources that vanish near~$\dOm$.

\begin{lemma}[sources supported away from the boundary]\label{lem:cutoff}
Let (A1) and (A4) hold, and let $N\ge0$ be even.
Let $B\subset\Om$ be an open ball of radius $r_0$, and let $f\in L^2(\Om)$ vanish outside the concentric ball of radius $r_0/2$.
Then
\[
  X_N(f)-X_N^\infty(f^0)\le\frac{16}{(\sigt r_0)^2}\,\frac{\|f\|^2}{\sigt}.
\]
\end{lemma}

\begin{proof}
After translation, we may assume that $B=B(0,r_0)$.
We use the cutoff function $\zeta(r)=\min\{1,\max\{0,3-4|r|/r_0\}\}$, which is Lipschitz continuous with $|\nabla\zeta|\le4/r_0$, equals one on $B(0,r_0/2)$, and vanishes outside $B(0,3r_0/4)$.
Let $\chi\in\Wp_N$ be the solution of~\eqref{eq:EL} on $W=\Wp_N$, so that $X_N(f)=(f,\PP\chi)=b(\chi,\chi)$ by~\eqref{eq:XWformula}.
Since $\zeta$ does not depend on $s$ and has compact support in $\Om$, the functions $\zeta\chi$ and $\zeta^2\chi$ belong to $\Wp_N$ and vanish near $\dOm$, and the extension $w$ of $\zeta\chi$ by zero belongs to $\Wp_N(\Rd)$.
Moreover, $\PP(\zeta\chi)=\zeta\,\PP\chi$ and $\PP(\zeta^2\chi)=\zeta^2\,\PP\chi$ coincide with $\PP\chi$ on $B(0,r_0/2)$, and $f$ vanishes outside this ball, so that
\begin{equation}\label{eq:cutofftest}
  (f^0,\PP w)=\big(f,\PP(\zeta^2\chi)\big)=(f,\PP\chi)=X_N(f).
\end{equation}
Inserting $w$ into the definition of $X_N^\infty$, see~\eqref{eq:XYm}, gives
\[
  X_N^\infty(f^0)\ge2\operatorname{Re}(f^0,\PP w)-b^\infty(w,w)=2X_N(f)-b^\infty(w,w),
\]
and it remains to bound $b^\infty(w,w)$.
Since $\zeta$ is real-valued, the product rule gives
\[
  |s\cdot\nabla(\zeta\chi)|^2=\operatorname{Re}\Big(s\cdot\nabla\chi\ \overline{s\cdot\nabla(\zeta^2\chi)}\Big)+|(s\cdot\nabla\zeta)\,\chi|^2
\]
almost everywhere in $\Om\times\Sph$.
We divide by $\sigt$, integrate, and add $\sigt\|\zeta\chi\|^2=\sigt(\chi,\zeta^2\chi)$.
Since the boundary term of $b(\chi,\zeta^2\chi)$ vanishes, this yields
\[
  b^\infty(w,w)=\operatorname{Re}b(\chi,\zeta^2\chi)+\frac1{\sigt}\|(s\cdot\nabla\zeta)\chi\|^2
  =X_N(f)+\frac1{\sigt}\|(s\cdot\nabla\zeta)\chi\|^2,
\]
where $b(\chi,\zeta^2\chi)=\big(f,\PP(\zeta^2\chi)\big)=X_N(f)$ by~\eqref{eq:EL} and~\eqref{eq:cutofftest}.
Finally, $\sigt\|\chi\|^2\le b(\chi,\chi)=(f,\PP\chi)\le\|f\|\,\|\chi\|$ gives $\|\chi\|\le\|f\|/\sigt$, and $|s\cdot\nabla\zeta|\le|\nabla\zeta|\le4/r_0$ completes the proof.
\end{proof}

\begin{proof}[Proof of Theorem~\ref{thm:sharp}]
The lower bound is Theorem~\ref{thm:strict}.

\textit{Step 1: the test source.}
To make the Fourier contribution small, we cut off a plane wave to an inscribed ball, with a frequency that maximizes $\widehat{\mathcal G}_N$.
By~\eqref{eq:deltafactor}, the nonnegative function $\delta_N$ vanishes exactly at the maximizers of $\widehat{\mathcal G}_N$ in $(0,\infty)$, since $\rr=\rho_{\infty,N}(c)$.
After translation, we may assume that $B(0,r_0)\subset\Om$ with $r_0=T/\sigt$.
Let $\lambda_*>0$ be a maximizer of $\widehat{\mathcal G}_N$, see Proposition~\ref{prop:symbol}, and fix a unit vector $\omega_*$ and a real $h\in C_c^\infty(B(0,1/2))$ with $\|h\|=1$.
In~\eqref{eq:gapquotient}, we insert
\[
  f(r)=r_0^{-d/2}\,h(r/r_0)\,e^{\mathrm i\sigt\lambda_*\omega_*\cdot r}.
\]
Then $\|f\|=1$, and $f$ vanishes outside $B(0,r_0/2)$.
By the dilation and modulation rules of the Fourier transform, $\widehat{f^0}(\xi)=r_0^{d/2}\,\hat h\big(r_0(\xi-\sigt\lambda_*\omega_*)\big)$.
Since $r_0\sigt=T$, the substitution $\xi=\sigt(\lambda_*\omega_*+\xi'/T)$ gives $r_0(\xi-\sigt\lambda_*\omega_*)=\xi'$ and $\mathrm d\xi=r_0^{-d}\,\mathrm d\xi'$, and hence
\begin{equation}\label{eq:testsource}
  |\widehat{f^0}(\xi)|^2\,\mathrm d\xi=|\hat h(\xi')|^2\,\mathrm d\xi',\qquad
  \frac{|\xi|}{\sigt}=\lambda_T(\xi')=\Big|\lambda_*\omega_*+\frac{\xi'}T\Big|,\qquad
  |\lambda_T(\xi')-\lambda_*|\le\frac{|\xi'|}T .
\end{equation}

\textit{Step 2: the Fourier contribution.}
By Step~1, $\delta_N\ge0$ vanishes at $\lambda_*$.
Since $\delta_N$ is real analytic on $(0,\infty)$ by Proposition~\ref{prop:symbol} and $\lambda_*$ is an interior minimum, we have $\delta_N'(\lambda_*)=0$, and hence $\delta_N(\lambda)\le C(\lambda-\lambda_*)^2$ near $\lambda_*$.
Away from $\lambda_*$, the function $(\lambda-\lambda_*)^2$ is bounded from below and $\delta_N\le\rr/c+1$.
Together, this gives
\[
  \delta_N(\lambda)\le C_\delta(\lambda-\lambda_*)^2\qquad\text{for all }\lambda>0,
\]
with $C_\delta$ depending only on $N$ and $c$.
By~\eqref{eq:testsource}, the Fourier contribution satisfies
\[
  \frac1{\sigt}\int_{\Rd}\delta_N\big(\lambda_T(\xi')\big)\,|\hat h(\xi')|^2\,\mathrm d\xi'
  \le\frac{C_\delta}{\sigt T^2}\int_{\Rd}|\xi'|^2|\hat h(\xi')|^2\,\mathrm d\xi'=\frac{C_\delta\,\|\nabla h\|^2}{\sigt T^2},
\]
where the last identity is Plancherel's identity for $\nabla h$.

\textit{Step 3: the boundary contribution.}
Lemma~\ref{lem:cutoff} with $B=B(0,r_0)$, $\|f\|=1$, and $\sigt r_0=T$ shows that the boundary contribution satisfies
\[
  (1-\rr)\big(X_N(f)-X_N^\infty(f^0)\big)\le\frac{16\,(1-\rr)}{\sigt T^2}.
\]

\textit{Step 4: the denominator.}
It remains to bound the denominator from below by a multiple of $1/\sigt$, also for $c=1$.
Since $X_N\le X$ and $X(f)=X^\infty(f^0)$, Lemma~\ref{lem:symbols} and~\eqref{eq:testsource} give
\begin{align*}
 Z(f)-X_N(f)&\ge\frac1{\sigt}\int_{\Rd}\Big(\frac1c-\widehat X\big(\lambda_T(\xi')\big)\Big)|\hat h(\xi')|^2\,\mathrm d\xi'\\
 &\ge\frac{1}{2\sigt}\Big(\frac1c-\widehat X(\lambda_*)\Big).
\end{align*}
Indeed, on the half-space $\xi'\cdot\omega_*\ge0$ we have $\lambda_T(\xi')\ge\lambda_*$, and $\widehat X$ is decreasing.
This half-space carries half the mass of $|\hat h|^2$ since $h$ is real.
We insert the three estimates in~\eqref{eq:gapquotient}, i.e., we divide the sum of the Fourier and boundary contributions by the lower bound for the denominator.
For every bounded convex domain $\Om$, this gives
\[
  \rr-\rho(\mathcal G_N)\le\frac{2c\,\big(C_\delta\|\nabla h\|^2+16\,(1-\rr)\big)}{1-c\,\widehat X(\lambda_*)}\,\frac1{T^2},
\]
where $\widehat X(\lambda_*)<1$, and the constant depends only on $N$, $c$, and $d$, as $h$ depends only on $d$.
\end{proof}

Since $C$ is independent of $\Om$ and $T$ is arbitrarily large for dilations of $\Om$, $\rho_{\infty,N}(c)$ is the smallest constant that bounds $\rho(\mathcal G_N)$ for all bounded convex domains if $\sigs=c\sigt$.
It is attained on none of them by Theorem~\ref{thm:strict}.

\section{Dependence on the degree of the correction space}\label{sec:orderN}

By Corollary~\ref{cor:mono}, the rate on a fixed domain does not increase with $N$.
We show that the infinite-medium rate $\rho_{\infty,N}(c)$ decays like $c\,C_*/N$, where
\[
  C_*=\frac\pi2\,\max_{x>0}\psi(x)\approx0.43741,\qquad\psi(x)=x(1-\tanh x).
\]

\begin{theorem}[bounds in $N$]\label{thm:asympN}
Let $N\ge0$ be even and $c\in(0,1]$.
Then
\begin{equation}\label{eq:asymNlow}
  \rho_{\infty,N}(c)\ge\frac{c\,C_*}{N+3},
\end{equation}
and, if $N\ge2$,
\begin{equation}\label{eq:asymN}
  \rho_{\infty,N}(c)\le\frac{c\,C_*}{N}.
\end{equation}
\end{theorem}

Theorem~\ref{thm:asympN} follows by inserting two-sided bounds for the best-approximation error~\eqref{eq:XminusY} into~\eqref{eq:Gsymbol} and maximizing over $\lambda$.
Lemma~\ref{lem:angular} provides these bounds in terms of $\upsilon=\operatorname{arcsinh}(1/\lambda)$, which reduces the maximization over $\lambda$ to that of the single function $\psi$, at $N\upsilon$ for the upper and at $(N+3)\upsilon$ for the lower bound.
Its proof uses elementary trigonometric and hyperbolic identities, which can be found in~\cite[Ch.~4]{NIST2010}.
Recall that $p_*\in\mathbb H_N$ denotes the best approximation of $g_\lambda$ with respect to $\|\cdot\|_\lambda$, i.e., the minimizer in~\eqref{eq:XminusY}.

\begin{lemma}[angular approximation]\label{lem:angular}
Let $N\ge0$ be even, $\lambda>0$, and $\upsilon=\operatorname{arcsinh}(1/\lambda)$.
Then
\begin{equation}\label{eq:quaderr}
  \frac\pi4\,\sinh(2\upsilon)\,\big(1-\tanh((N+3)\upsilon)\big)
  \le\widehat X(\lambda)-\widehat X_N(\lambda)
  \le\frac\pi2\,\tanh(\upsilon)\,\big(1-\tanh((N+2)\upsilon)\big).
\end{equation}
\end{lemma}

\begin{proof}
\textit{Step 1: reduction to a trigonometric problem.}
Let $D(\varphi)=1+\lambda^2\sin^2\varphi$ and $\mathcal C_N=\operatorname{span}_{\mathbb R}\{\cos(2k\varphi):0\le k\le N/2\}$, which is the space of real even polynomials in $\sin\varphi$ of degree at most $N$, since $\cos(2k\varphi)$ is the Chebyshev polynomial of degree $k$ in $\cos(2\varphi)=1-2\sin^2\varphi$.
By~\eqref{eq:polar} and evenness, we have, for real even polynomials $p$,
\[
  \|g_\lambda-p\|_\lambda^2=\int_0^1\frac{\big(1-(1+\lambda^2\mu^2)p(\mu)\big)^2}{1+\lambda^2\mu^2}\,\mathrm d\mu .
\]
Since $p_*$ is a real even polynomial in $\mu$ of degree at most $N$, see Section~\ref{sec:symbols},~\eqref{eq:XminusY} and the substitution $\mu=\sin\varphi$ thus give
\begin{equation}\label{eq:trigmin}
 \widehat X-\widehat X_N
 =\min_{p\in\mathcal C_N}\int_0^{\pi/2}\frac{(1-Dp)^2}{D}\cos\varphi\,\mathrm d\varphi .
\end{equation}
Since $\lambda\sinh\upsilon=1$, we have $2\sinh^2\upsilon\,D=\cosh(2\upsilon)-\cos(2\varphi)$.
Hence, $1/(D\tanh\upsilon)$ is the Poisson kernel $\sinh(2\upsilon)/\big(\cosh(2\upsilon)-\cos(2\varphi)\big)$ with radius $e^{-2\upsilon}$ at the angle $2\varphi$, whose Fourier series~\cite[Eq.~(1.15.12)]{NIST2010} gives the uniformly convergent expansion
\[
 \frac1D=\tanh\upsilon\sum_{k\in\mathbb Z}e^{-2|k|\upsilon}e^{2\mathrm ik\varphi}
 =\tanh\upsilon\,\Big(1+2\sum_{k\ge1}e^{-2k\upsilon}\cos(2k\varphi)\Big).
\]
By the orthogonality of the functions $\cos(2k\varphi)$ in $L^2(0,\pi/2)$, we obtain
\begin{equation}\label{eq:Ik}
 I_k=\int_0^{\pi/2}\frac{\cos(2k\varphi)}{D}\,\mathrm d\varphi=\frac\pi2\tanh\upsilon\,e^{-2k\upsilon}\qquad\text{for all integers }k\ge0 .
\end{equation}

We next compare the weight $\cos\varphi$ in~\eqref{eq:trigmin} with the weights $1$ and $\cos^2\varphi$, for which the minimum can be computed explicitly.

\textit{Step 2: comparison of weights.}
For $j\in\{0,1\}$, let
\[
  Q_j=\min_{p\in\mathcal C_N}\int_0^{\pi/2}\frac{(1-Dp)^2}{D}\cos^{2j}\varphi\,\mathrm d\varphi .
\]
Since $\cos^2\varphi\le\cos\varphi\le1$ on $[0,\pi/2]$, we obtain from~\eqref{eq:trigmin} that $Q_1\le\widehat X-\widehat X_N\le Q_0$.
Let $j\in\{0,1\}$, let $m=N+2+j$, and let $p$ be the minimizer for $Q_j$.
The optimality condition reads
\[
  \int_0^{\pi/2}(1-Dp)\,q\,\cos^{2j}\varphi\,\mathrm d\varphi=0\qquad\text{for all }q\in\mathcal C_N .
\]
The functions $\cos((2k+j)\varphi)$, $k\ge0$, are mutually orthogonal in $L^2(0,\pi/2)$, and the product-to-sum formula for cosines shows that $\{q\cos^j\varphi:q\in\mathcal C_M\}=\operatorname{span}\{\cos((2k+j)\varphi):0\le k\le M/2\}$ for every even $M\ge0$.
Since $D=1+\frac{\lambda^2}2\big(1-\cos(2\varphi)\big)$, we have $1-Dp\in\mathcal C_{N+2}$.
Hence, the function $(1-Dp)\cos^j\varphi$ lies in the span for $M=N+2$ and, by the optimality condition, is orthogonal to the span for $M=N$, i.e.,
\[
  (1-Dp)\cos^j\varphi=A\cos(m\varphi)\qquad\text{with some }A\in\mathbb R .
\]
This identity between trigonometric polynomials extends to all $\varphi\in\mathbb C$.
Evaluating it at $\varphi=\mathrm i\upsilon$, where $D=1-\lambda^2\sinh^2\upsilon=0$, gives $A=\cosh^j\upsilon/\cosh(m\upsilon)$.
Since $(1-Dp)/D=1/D-p$, the optimality condition with $q=p$ gives
\[
  Q_j=\int_0^{\pi/2}\frac{1-Dp}{D}\cos^{2j}\varphi\,\mathrm d\varphi
  =A\int_0^{\pi/2}\frac{\cos(m\varphi)\cos^j\varphi}{D}\,\mathrm d\varphi .
\]
By~\eqref{eq:Ik}, the last integral equals $I_{N/2+1}$ for $j=0$ and $\frac12\big(I_{N/2+1}+I_{N/2+2}\big)$ for $j=1$, i.e., $\frac\pi2\tanh\upsilon\cosh^j\upsilon\,e^{-m\upsilon}$ in both cases.
Since $e^{-x}/\cosh x=1-\tanh x$, we obtain
\[
  Q_j=\frac\pi2\tanh\upsilon\cosh^{2j}\upsilon\,\big(1-\tanh((N+2+j)\upsilon)\big),\qquad j\in\{0,1\}.
\]
Since $\tanh\upsilon\cosh^2\upsilon=\frac12\sinh(2\upsilon)$, the bounds $Q_1\le\widehat X-\widehat X_N\le Q_0$ are~\eqref{eq:quaderr}.
\end{proof}

\begin{proof}[Proof of Theorem~\ref{thm:asympN}]
Let $\lambda>0$, so that $1/\lambda=\sinh\upsilon$.
Since $1-g_\lambda(\mu)=\mu^2/(\sinh^2\upsilon+\mu^2)$, the Cauchy--Schwarz inequality and~\eqref{eq:polar} give
\[
  1-\widehat X=\PP\Big(\frac{\mu^2}{\sinh^2\upsilon+\mu^2}\Big)\ge\PP\Big(\frac{|\mu|}{\sqrt{\sinh^2\upsilon+\mu^2}}\Big)^2
  =\Big(\int_0^1\frac{\mu\,\mathrm d\mu}{\sqrt{\sinh^2\upsilon+\mu^2}}\Big)^2=e^{-2\upsilon},
\]
since the integral equals $\cosh\upsilon-\sinh\upsilon$.
Since $\widehat X_N\le\widehat X$ and $c\le1$, we obtain $1\ge1-c\widehat X_N\ge1-\widehat X\ge e^{-2\upsilon}$.
Since $\cosh$ is increasing on $[0,\infty)$, we have
\[
  e^{2\upsilon}\big(1-\tanh((N+2)\upsilon)\big)=\frac{e^{-N\upsilon}}{\cosh((N+2)\upsilon)}\le\frac{e^{-N\upsilon}}{\cosh(N\upsilon)}=1-\tanh(N\upsilon).
\]
Together with~\eqref{eq:Gsymbol},~\eqref{eq:quaderr}, $\sinh(2\upsilon)\ge2\upsilon$, and $\tanh\upsilon\le\upsilon$, we obtain
\[
  \frac{c\pi}{2}\,\frac{\psi((N+3)\upsilon)}{N+3}
  \le c\,\big(\widehat X-\widehat X_N\big)
  \le\widehat{\mathcal G}_N(\lambda)
  \le c\,e^{2\upsilon}\big(\widehat X-\widehat X_N\big)
  \le\frac{c\pi}{2}\,\frac{\psi(N\upsilon)}{N},
\]
where the second and third inequalities follow from~\eqref{eq:Gsymbol} and $1\ge1-c\widehat X_N\ge e^{-2\upsilon}$, the last inequality requires $N\ge2$, and we used $\upsilon\,\big(1-\tanh(m\upsilon)\big)=\psi(m\upsilon)/m$ for $m\in\{N,N+3\}$.
As $\lambda$ ranges over $(0,\infty)$, so does $\upsilon$.
Since $\psi'(x)=(1-\tanh x)\big(1-x(1+\tanh x)\big)$ and $x\mapsto x(1+\tanh x)$ is increasing, $\psi$ is maximal on $(0,\infty)$ at the unique root $x_*\approx0.63923$ of $x(1+\tanh x)=1$, where $\psi(x_*)=2x_*-1$.
Taking the supremum over $\lambda>0$ and using~\eqref{eq:rhoinf} and $\max_{x>0}\psi(x)=2C_*/\pi$, we obtain~\eqref{eq:asymNlow} and~\eqref{eq:asymN}.
\end{proof}

By~\eqref{eq:asymNlow},~\eqref{eq:asymN}, and $0\le\frac1N-\frac1{N+3}\le\frac3{N^2}$, we have $\rho_{\infty,N}(c)=c\,C_*/N+\mathcal O(c/N^2)$ as $N\to\infty$, uniformly in $c\in(0,1]$.

Theorem~\ref{thm:main} and~\eqref{eq:asymN} give the following bound.

\begin{corollary}[decay in $N$]\label{cor:decayN}
Let (A1)--(A4) hold with $c\in(0,1]$.
Then $\rho(\mathcal G_N)\le c\,C_*/N$ for every even $N\ge2$.
\end{corollary}

\begin{remark}[Gauss--Legendre quadrature]\label{rem:GL}
Let $\pm \mu_1,\dots,\pm \mu_L$, $L=N/2+1$, be the zeros of the Legendre polynomial $P_{N+2}$, and let $\varpi_j$ be the Gauss--Legendre weight of $\mu_j$ for the interval $[-1,1]$~\cite[Sec.~3.5(v)]{NIST2010}.
Since $p_*$ is the orthogonal projection, $(p_*-g_\lambda,q)_\lambda=0$, i.e., $\PP\big(((1+\lambda^2\mu^2)p_*-1)\,q\big)=0$ for all $q\in\mathbb H_N$.
Since $p_*$ is a polynomial in $\mu$, see Section~\ref{sec:symbols},~\eqref{eq:polar} gives, for zonal $q$,
\[
  \int_{-1}^1\big[(1+\lambda^2\mu^2)p_*(\mu)-1\big]q(\mu)\,\mathrm d\mu=0
\]
for every even polynomial $q$ of degree at most $N$, and by symmetry for every odd polynomial.
Hence, the even polynomial $(1+\lambda^2\mu^2)p_*-1$ of degree at most $N+2$ is orthogonal to all polynomials of degree at most $N+1$ and is thus a multiple of $P_{N+2}$, and $p_*$ interpolates $g_\lambda$ at $\pm \mu_j$.
Since the $(N+2)$-point Gauss--Legendre rule is exact for $p_*$ and $p_*(\mu_j)=g_\lambda(\mu_j)$, we obtain
\begin{equation}\label{eq:XNGL}
  \widehat X_N(\lambda)=\frac12\int_{-1}^1p_*\,\mathrm d\mu=\sum_{j=1}^L\varpi_j\,p_*(\mu_j)=\sum_{j=1}^{L}\frac{\varpi_j}{1+\lambda^2\mu_j^2};
\end{equation}
i.e., $\widehat X_N(\lambda)$ is the $(N+2)$-point Gauss--Legendre approximation of $\widehat X(\lambda)$, in agreement with the classical equivalence of the spherical-harmonics ($P_{N+1}$) and discrete-ordinates approximations in slab geometry~\cite[Sec.~3, p.~49]{Keller1960}.
For $c=1$, inserting~\eqref{eq:XNGL} into~\eqref{eq:Gsymbol} and maximizing numerically over $\lambda$ gives $\rho_{\infty,N}(1)\approx0.2247$, $0.1109$, and $0.0736$ for $N=0,2,4$, which agree with the values tabulated for $P_{N+1}$ acceleration in slab geometry~\cite[Table~I]{MillerLarsen1986}, and $(N+2)\,\rho_{\infty,N}(1)\approx0.4397$ for $N=10$, close to the constant $C_*\approx0.4374$ of Theorem~\ref{thm:asympN}.
\end{remark}

\section{Conclusions}\label{sec:open}

For constant total cross section, the infinite-medium rates $\rho_{\infty,N}(c)$ strictly bound the rates of DSA with the isotropic and with the higher-order correction spaces on every bounded convex domain, also for variable scattering cross section.
For constant scattering ratio, the infinite-medium rates cannot be improved uniformly in the domain.
They decay like $c\,C_*/N$ in the degree $N$ of the correction space.
For $c=1$, which includes pure scattering, we obtained a coercivity estimate of order $\sigt^{-2}$.
For variable total cross section, we obtained a bound below the source iteration bound $c$ that depends only on $c$, $N$, and the contrast.
A conforming Galerkin discretization generally restricts both the transport space and the correction space.
Restricting only the transport space to a space that contains the correction space does not increase the rate by Remark~\ref{rem:angle}.
Restricting the correction space does not decrease the rate by Corollary~\ref{cor:mono}.
Their combined effect on discrete iterations is left to future research.
The sharpness of the bound for variable total cross section, the influence of material interfaces, and extensions to nonconvex domains and to anisotropic scattering remain open questions.

\section*{Declaration on the use of AI tools}
Generative AI tools were used in developing and revising mathematical arguments and in drafting and editing the exposition.
The author reviewed and verified all mathematical statements, proofs, and references.
The author takes full responsibility for the content of the manuscript.

\bibliographystyle{abbrvnat}
\bibliography{references}

\end{document}